\documentclass{amsart}
\usepackage[T1]{fontenc}
\usepackage{lmodern}
\usepackage{amsmath,amssymb,amscd}
\usepackage{enumitem}
\usepackage{xcolor}

\usepackage[colorlinks=true,linkcolor=blue,citecolor=blue,urlcolor=blue]{hyperref}

\newtheorem{theorem}{Theorem}[section]
\newtheorem{lemma}[theorem]{Lemma}
\newtheorem{proposition}[theorem]{Proposition}
\newtheorem{corollary}[theorem]{Corollary}
\theoremstyle{definition}
\newtheorem{definition}[theorem]{Definition}
\newtheorem{example}[theorem]{Example}
\newtheorem{convention}[theorem]{Convention}
\theoremstyle{remark}
\newtheorem{remark}[theorem]{Remark}

\newcommand{\br}{\mathbb R}
\newcommand{\bz}{\mathbb Z}
\newcommand{\bc}{\mathbb C}
\newcommand{\id}{\mathrm{id}}

\newcommand{\interior}{\mathrm{int}}
\newcommand{\cl}{\mathrm{cl}}
\newcommand{\inclusion}{\mathrm{inclusion}}
\newcommand{\ho}{\mathrm{holink}}
\newcommand{\hos}{\mathrm{holink}_s}

\newcommand{\co}{\colon}
\newcommand{\cyl}{\mathrm{cyl}}
\newcommand{\ocyl}{\overset{\circ}{\cyl}}
\newcommand{\Wh}{\operatorname{Wh}}
\newcommand{\ev}{\operatorname{ev}}

\title[Stratified rigidity of quasitoric manifolds]{Stratified rigidity of quasitoric manifolds}

\author{I. Gkeneralis}
\address{Department of Mathematics, Aristotle University of Thessaloniki,\newline 541 24 Thessaloniki, Greece}
\email{igkeneralis@math.auth.gr}

\author[B.~Hughes]{B. Hughes}
\address{Department of Mathematics\\ Vanderbilt University\\ Nashville, TN 37240 U.S.A.}
\email{bruce.hughes@vanderbilt.edu}

\author[V.~Metaftsis]{V. Metaftsis}
\address{Department of Mathematics\\ University of the Aegean\\ Karlovassi, 832 00 Samos, Greece}
\email{vmet@aegean.gr}

\author[S.~Prassidis]{S. Prassidis}
\address{Department of Mathematics, National and Kapodistrian University of Athens,\newline 157 84 Panepistimiopolis, Athens, Greece}
\email{efprass@math.uoa.gr}


\begin{document}

\begin{abstract}
A quasitoric manifold $M$ is stratified by the preimages of the open faces of its orbit polytope. We prove that this stratification is topologically rigid: if $X$ is a compact manifold stratified space and $f\colon X\to M$ is a stratified homotopy equivalence which is a homeomorphism on a closed union $Y$ of strata containing all strata of dimension at most four, then $f$ is stratified homotopic rel $Y$ to a homeomorphism. The proof is by induction on the skeleta. It uses Quinn's mapping cylinder neighborhoods, Hughes' stratified fibrations, and a fibered controlled rigidity theorem of Farrell and Hsiang.
\end{abstract}

\maketitle

\setcounter{tocdepth}{1}
\enlargethispage{3pt}

\section{Introduction}\label{sec:intro}

Quasitoric manifolds were introduced by Davis and Januszkiewicz~\cite{DavisJan1991} as topological analogues of nonsingular projective toric varieties. A quasitoric manifold $M^{2n}$ admits a locally standard action of the torus $T^n$, i.e., an action which is locally modeled on the standard action of $T^n$ on $\bc^n$, and the orbit space is a simple convex polytope $P$ of dimension $n$. The orbit map $\pi\colon M\to P$ has the following relation to orbit types. The preimages of the relative interiors of the faces are the connected components of the orbit-type sets. Indeed, the stabilizer is constant over each open face and increases in dimension on its frontier. Distinct faces can have the same stabilizer, as happens at the vertices.

Rigidity questions for quasitoric manifolds arise in several different settings, depending on the geometric or algebraic structure retained by the maps under consideration. In the equivariant category, topological rigidity of quasitoric manifolds under suitable locally linear hypotheses was established in~\cite{MP2018}. An analogous equivariant rigidity theorem for quoric manifolds was obtained in~\cite{GP2025}. These results exploit the presence of the group action, which is required to be respected by the homotopy equivalences.

In contrast, quasitoric manifolds are generally not rigid in the ordinary topological category. Although they are simply connected and have integral cohomology concentrated in even degrees~\cite{DavisJan1991}, their homotopy type need not determine their homeomorphism type. Indeed, for $n\geq 3$, the surgery exact sequence implies that the topological structure set $\mathcal{S}^{\mathrm{TOP}}(M^{2n})$ is infinite. Already for $\mathbb{C}P^n$, $n\geq 3$, there exist infinitely many pairwise non-homeomorphic manifolds having the same homotopy type; see~\cite{Rosenberg2001}. Thus ordinary homotopy equivalence alone does not provide sufficient information for topological rigidity.

A different perspective is offered by the cohomological rigidity problem of Masuda and Suh~\cite{MasudaSuh2008}, which asks whether the integral cohomology ring determines the homeomorphism type within the class of quasitoric manifolds. The difference with ordinary homotopy rigidity is that this problem restricts both spaces to be quasitoric manifolds, but it does not require the comparison to be equivariant. The cohomological, equivariant, and ordinary rigidity problems therefore concern different kinds of information associated with a quasitoric manifold.

The purpose of the present paper is to investigate rigidity in a fourth setting, that of manifold stratified spaces. Rather than retaining the torus action itself, we retain the stratification induced by the preimages of the relative interiors of the faces of the orbit polytope. If $F$ is a face of dimension $k$, the corresponding stratum is
\[
S_F=\pi^{-1}(\operatorname{int}F)\cong T^k\times\mathbb{R}^k.
\]
Thus every stratum is aspherical, with free abelian fundamental group, while the stratification also records how these strata fit together through their frontier relations and homotopy links.

Our main result gives an affirmative answer, provided the stratified homotopy equivalence is already a homeomorphism on the strata of dimension at most four.

\begin{theorem}[Stratified rigidity of quasitoric manifolds]\label{main_thm}
Let $M$ be a quasitoric manifold, stratified by the sets $S_F$. Let $X$ be a compact manifold stratified space, and let $f\colon X\to M$ be a stratified homotopy equivalence which restricts to a homeomorphism on a closed union $Y$ of strata of $X$ containing all strata of dimension at most four. Then $f$ is stratified homotopic rel $Y$ to a homeomorphism.
\end{theorem}

The terminology is explained in Section~\ref{sec: manifold stratified spaces}. Stratified maps are taken with respect to a fixed bijection between the strata of $X$ and the strata $S_F$ of $M$ (Definition~\ref{def:equivalence}). The Main Theorem also holds when $M$ is stratified by the sets $M_k$ (Remark~\ref{rem:grouped}). Notice that the strata of dimension at most four are held fixed. The reason is that the methods that we use, namely Quinn's end theory, controlled topology and topological rigidity of $T^k\times D^k$ rel boundary, require dimension at least five, and the theorem of Farrell and Hsiang used in Section~\ref{sec:straighten} requires dimension at least six.

\begin{theorem}\label{thm:intro-dimension}
Let $f\colon X\to M$ be a stratified homotopy equivalence from a compact manifold stratified space to a quasitoric manifold, stratified as in the Main Theorem. Then $f$ induces a bijection between the components of corresponding strata, and corresponding components have the same dimension. In particular, the strata of $X$ corresponding to $M_k$ are $2k$-manifolds, and the strata of $X$ of dimension at most four are those corresponding to $M_0$, $M_1$ and $M_2$.
\end{theorem}

Theorem~\ref{thm:intro-dimension} follows from Proposition~\ref{prop:proper-dimension}, which only uses properness, and Corollary~\ref{cor:X-strata}. In particular, if $n\le2$, then every stratum of $X$ has dimension at most four. Hence $Y=X$, and $f$ is a homeomorphism by Corollary~\ref{cor:X-strata}. Thus the Main Theorem holds trivially for $n\le2$.

We now describe the idea of the proof. The proof of the Main Theorem is by induction on the skeleta. By Theorem~\ref{thm:intro-dimension}, $X_{\le2}\subseteq Y$, so the hypothesis on $f|_Y$ makes $f$ a homeomorphism on $X_{\le2}$. Suppose that $f$ has been made a homeomorphism on $X_{\le k-1}\cup Y$, where $k\ge3$. The inductive step consists of the following six parts.
\begin{enumerate}
\item The skeleton $X_{\le k-1}$ has a mapping cylinder neighborhood in $X_{\le k}$, its frontier need not be a manifold. Its existence follows from Quinn's theorem~\cite{Quinn1988}, because the local fundamental groups, transported from $M$ along $f$, are free abelian, and their lower $K$-theory vanishes.
\item After a stratified homotopy, $f$ maps this neighborhood into the target neighborhood, and the restriction is a stratified homotopy equivalence rel the lower skeleton.
\item The restriction is made level preserving near the lower skeleton. Then the high levels are controlled homotopy equivalences over $M_{\le k-1}$.
\item The neighborhood map is deformed to a map which is a homeomorphism near the lower skeleton. This is done in slabs of the mapping cylinder, face by face, using the theorem of Farrell and Hsiang. 
\item The complementary pieces are homotopy equivalences onto cores $T^k\times D^k$ which are homeomorphisms on the boundary. They are homotopic rel boundary to homeomorphisms by topological rigidity of $T^k\times D^k$ rel boundary, a known case of the Borel conjecture~\cite{DavisHillman2025}.
\item Finally, the resulting homotopy on $X_{\le k}$ extends over $X$, rel $Y$, by a stratified homotopy extension theorem.
\end{enumerate}

The main new ingredient is part (4), which is carried out in Proposition~\ref{prop:straighten}. Let us explain it in more detail. For $1\le k\le n$, the skeleton $M_{\le k-1}$ has a mapping cylinder neighborhood in $M_{\le k}$ (Proposition~\ref{prop:targetcyl}) whose frontier
\[
 E_k=\coprod_{\dim F=k}(T^n/\Lambda(F))\times\partial F
\]
is a disjoint union of copies of $T^k\times S^{k-1}$. The neighborhood map is $q_k\colon E_k\to M_{\le k-1}$, $(\bar t,u)\mapsto[t,u]$. Proposition~\ref{prop:straighten} deforms a level preserving homotopy equivalence between mapping cylinders over $M_{\le k-1}$, one of them the mapping cylinder of $q_k$, to a map which is a homeomorphism near $M_{\le k-1}$. Near $M_{\le k-1}$ the levels of such an equivalence are homotopy equivalences with small control over $M_{\le k-1}$. On the other hand, the control map $q_k$ has local fundamental groups $\bz^{k-j}$, whose rank depends on the stratum, and we do not know a controlled surgery exact sequence which applies to it. Instead, for each $k$-face $F$ we cover $\partial F$ by thin regions around its proper faces $G$. Over the region around $G$, control over $\pi^{-1}(\partial F)$ agrees, up to a small error, with control over the base of the trivial torus bundle $(T^n/\Lambda(F))\times\partial F\to(T^n/\Lambda(G))\times\partial F$. A fibered controlled rigidity theorem of Farrell and Hsiang~\cite[Appendix, Theorem~A]{FH83} then makes the map a homeomorphism there. The regions are treated in order of decreasing dimension of $G$, and their sizes are chosen so that later steps do not destroy what was achieved before.

Part (4) relies on the theorem of Farrell and Hsiang~\cite{FH83}, whose proof is given in~\cite{MR711990}. Parts (2) and (6) rely on Hughes'
theorem that stratified holink evaluation is a stratified fibration~\cite{Hughes1999}. 

The paper is organized as follows. Section~\ref{sec: manifold stratified spaces} recalls the necessary background on manifold stratified spaces, including properness, stratum dimensions, and homotopy links. In Section~\ref{sec:quasitoric}, we describe the natural stratification of quasitoric manifolds, establish its basic properties, construct explicit mapping cylinder neighborhoods of the skeleta, and identify the corresponding local fundamental groups. Section~\ref{sec:cylinders} develops the controlled homotopy theory of mapping cylinders, while Section~\ref{sec:SHEP} establishes a stratified homotopy extension theorem and constructs mapping cylinder neighborhoods in the source. In Section~\ref{sec:germs}, we compare the resulting neighborhood germs up to stratified homotopy. The main technical argument is developed in Section~\ref{sec:straighten}, where controlled equivalences are straightened near the lower skeleta and the complementary pieces are treated using relative topological rigidity. Finally, Section~\ref{sec:proof} assembles these results to prove Theorem~\ref{main_thm}.

\section{Basic notions on manifold stratified spaces}
\label{sec: manifold stratified spaces}

This section contains the basic definitions from the theory of stratifications as presented in Hughes~\cite{Hughes2002}, Hughes, Taylor, Weinberger, and Williams~\cite{HTWW}, and Quinn~\cite{Quinn1988}. In Section~\ref{sec: Quasitoric manifolds are manifold stratified spaces} we will prove that quasitoric manifolds are manifold stratified spaces with respect to their natural stratifications. 

\begin{definition}
A {\it stratification\/} of a space $X$ consists of an index set $\mathcal{I}$ and a locally finite partition $\{ X_i\}_{i\in\mathcal{I}}$ of locally closed subspaces of~$X$ (the $X_i$ are pairwise disjoint and their union is $X$). For $i\in\mathcal{I}$, $X_i$ is called the $i$-{\it stratum\/}. We say $X$ is a {\it space with a stratification\/}.
\end{definition}

For a space $X$ with a stratification $\{ X_i\}_{i\in\mathcal{I}}$, define a relation $\leq$ on the index set $\mathcal{I}$ by $i\leq j$ if and only if $X_i\subseteq\cl (X_j).$ The {\it Frontier Condition\/} is satisfied  if for every $i,j\in\mathcal{I}$, $X_i\cap\cl(X_j)\not=\emptyset$ implies $X_i\subseteq \cl(X_j)$, in which case $\leq$ is a partial ordering of $\mathcal{I}$ and  If $X$ is a space with a stratification satisfying the Frontier Condition and $Y$ is a locally closed union of strata of $X$, then $\cl(Y)\setminus Y$ is closed in $X$. If $X$ is a space with a stratification, then a map $f:Z\times A\to X$ is {\it stratum preserving along $A$\/} if for each $z\in Z$, $f(\{ z\}\times A)$ lies in a single stratum of~$X$. In particular, a map $f:Z\times I\to X$ is a {\it stratum preserving homotopy\/} if $f$ is stratum preserving along $I$. A homotopy $f:Z\times I\to X$ whose restriction to $Z\times [0,1)$ is stratum preserving along $[0,1)$ is said to be {\it nearly stratum preserving\/}.

\begin{definition}
Let $X$ be a space with a stratification $\{X_i\}_{i\in\mathcal{I}}$ and $Y\subseteq X$.

\begin{itemize}
    \item[(1)] $Y$ is {\it forward tame\/} in $X$ if there exist a neighborhood $U$ of $Y$ in $X$ and a  homotopy $h:U \times I\to X$ such that $h_0 = \inclusion:U\to X$, $h_t|Y = \inclusion:Y\to X$ for each $t\in I, h_1(U) = Y$, and  $h((U\setminus Y)\times [0,1)) \subseteq X\setminus Y.$
    \item[(2)] The {\it homotopy link\/} of $Y$ in $X$ is defined by 
    $$\ho(X,Y)=\{ \omega \in X^I ~|~ \omega(t) \in Y\text{ if and only if }t=0\}.$$
    \item[(3)] Let $x_0\in X_i\subseteq X$. The {\it local holink \/} (or {\it local homotopy link}) {\it at \/} $x_0$ is 
\[
\begin{split}
\ho(X,x_0)=\{\omega\in\ho(X,X_i):\ &\omega(0)=x_0,\ \text{and for some }j,\\
 &\omega(t)\in X_j\text{ for every }t\in(0,1]\}.
\end{split}
\]
\end{itemize}
\end{definition}

All path spaces are given the compact-open topology. Evaluation at $0$ defines a map $\ev_0\colon\ho(X,Y)\to Y$  called {\it holink evaluation\/}. There is a natural stratification of $\ho(X,x_0)$ into disjoint subspaces $\ho(X,x_0)_j = \{\omega\in\ho(X,x_0) ~|~ \omega(1)\in X_j\}.$

\begin{definition}\label{def:mss}
A space  $X$ with a stratification satisfying the Frontier Condition is a {\it manifold  stratified space\/} if the following four conditions are satisfied:
\begin{itemize}
    \item[(1)] {\it Forward tameness.} For each $k>i$, the stratum $X_i$ is forward tame in $X_i \cup X_k$.
    \item[(2)] {\it Normal fibrations.} For each $k>i$, the holink evaluation $\ev_0\colon\ho(X_i\cup X_k,X_i)\to X_i$ is a fibration.
    \item[(3)] {\it Compactly dominated local holinks.} For each $x_0\in X$, there exist a compact subset $C$ of the local homotopy link $\ho(X,x_0)$  and a stratum preserving homotopy $h:\ho(X,x_0)\times I\to\ho(X,x_0)$ such that $h_0 ={\rm id}$ and $h_1(\ho(X,x_0))\subseteq C$.
    \item[(4)] {\it Manifold strata property.}  $X$ is a locally compact, separable metric space, each stratum $X_i$ is a topological manifold (without boundary) and $X$ has only finitely many nonempty strata.
\end{itemize}
\end{definition}

A metric space $X$ with a stratification which satisfies the Frontier Condition and conditions (1) and (2) is a {\it homotopically stratified metric space\/} \cite[Definition 3.3]{Hughes1999}. All homotopically stratified metric spaces below have finitely many strata. In particular, manifold stratified spaces are homotopically stratified metric spaces.

Quinn~\cite{Quinn1988} works with filtrations instead. A {\it filtered space\/} is a metric space $X$ with a finite filtration $X^0\subseteq X^1\subseteq\cdots\subseteq X^m=X$ by closed subsets; its strata are the sets $X^i\setminus X^{i-1}$, where $X^{-1}=\varnothing$. It is {\it homotopically stratified in the sense of Quinn\/} if conditions (1) and (2) hold for all strata $X_i$, $X_k$ with $i<k$. The Frontier Condition is not assumed. If a stratification with finitely many strata satisfies the Frontier Condition, then the unions of the first $r$ strata in a linear extension of the order $\leq$ form a filtration by closed sets with the same strata, and the two notions agree. Indeed, if $i<k$ in this order and $X_i\not\subseteq\cl(X_k)$, then also $X_k\not\subseteq\cl(X_i)$, so $X_i\cap\cl(X_k)=\varnothing=X_k\cap\cl(X_i)$ by the Frontier Condition; thus $X_i$ is open and closed in $X_i\cup X_k$, and conditions (1) and (2) hold trivially for this pair.

\begin{definition}
A subset $A$ of a space $X$ with a stratification is a {\it pure subset\/} if $A$ is closed and is a union of strata of $X$.
\end{definition}

\begin{definition}\label{def:equivalence}
Let $X$ and $V$ be spaces with stratifications, together with a bijection between their sets of strata. A map $f\colon X\to V$ is \emph{stratified} if it maps each stratum of $X$ into the corresponding stratum of $V$. It is a \emph{stratified homotopy equivalence} if there are a stratified map $g\colon V\to X$ and homotopies $gf\simeq\id_X$ and $fg\simeq\id_V$ which are stratum preserving along $I$. A homotopy is \emph{rel $A$} if it is constant on $A$. If $A\subseteq X$ and $B\subseteq V$ are corresponding unions of strata and $f|_A\colon A\to B$ is a homeomorphism, then $f$ is a stratified homotopy equivalence \emph{rel $A$} if, in addition, $g|_B=(f|_A)^{-1}$ and the two homotopies are rel $A$ and rel $B$, respectively.
\end{definition}

\begin{convention}\label{conv:compact}
Metrizable spaces are given fixed metrics. Closed manifolds have no boundary. Mapping cylinders used as neighborhoods have an outer boundary, when the complement of the base in such a cylinder is called a stratum, this boundary is allowed. This does not affect the convention that the strata of manifold stratified spaces are manifolds without boundary.
\end{convention}

\paragraph*{\bf Properness and stratum dimensions} In this subsection we show that a proper stratified homotopy equivalence induces a bijection between the components of corresponding strata, and that corresponding components have the same dimension. This will be used to show that, in the Main Theorem, corresponding strata of $X$ and $M$ have the same dimension.

\begin{proposition}\label{prop:proper-dimension}
Let $X$ and $V$ be locally compact Hausdorff spaces with stratifications whose strata are topological manifolds without boundary, and let $f\colon X\to V$ be a stratified homotopy equivalence with stratified inverse $g$ and stratum preserving homotopies $H\colon gf\simeq\id_X$, $G\colon fg\simeq\id_V$. Suppose that $f$, $g$, $H$ and $G$ are proper. Then for every stratum $X_i$, $f$ induces a bijection $\pi_0(X_i)\to\pi_0(V_i)$, and corresponding components have the same dimension. The hypotheses hold whenever $X$ and $V$ are compact.
\end{proposition}

\begin{proof}
Since the strata correspond bijectively and $f(X_j)\subseteq V_j$ for all $j$, we have $f^{-1}(V_i)=X_i$. Similarly, $g^{-1}(X_i)=V_i$. Notice that each path $s\mapsto H(x,s)$ lies in a single stratum and ends at $x$. Hence it lies in the path component of $x$ in its stratum. The same holds for $G$.

Let $C$ be a component of the manifold $X_i$. It is open and closed in $X_i$. The connected set $f(C)$ lies in a component $C'$ of $V_i$. Since $g(f(x))=H(x,0)$ lies in the component of $x$, the connected set $g(C')$ meets $C$ and therefore lies in $C$. Thus $f|_C\colon C\to C'$ and $g|_{C'}\colon C'\to C$ are homotopy inverse, via the restrictions of $H$ and $G$. In particular $f$ induces a bijection of components, with inverse induced by $g$.

We claim that these restrictions are proper. Indeed, if $K\subseteq C'$ is compact, then $f^{-1}(K)$ is compact and contained in $X_i$, so $(f|_C)^{-1}(K)=f^{-1}(K)\cap C$ is a closed subset of $f^{-1}(K)$ and is compact. If $K\subseteq C$ is compact and $H(x,s)\in K$, then the path $H(x,\cdot)$ lies in $C$, so $x\in C$; hence $(H|_{C\times I})^{-1}(K)=H^{-1}(K)$ is compact. The same arguments apply to $g|_{C'}$ and $G|_{C'\times I}$. Hence $f|_C$ is a proper homotopy equivalence.

Recall that compactly supported singular cohomology $H^*_c(Z)=\varinjlim_K H^*(Z,Z\setminus K)$, $K$ compact, is contravariant for proper maps and invariant under proper homotopy: if $\Phi\colon Z_1\times I\to Z_2$ is proper and $K\subseteq Z_2$ is compact, then $L=\mathrm{pr}_1(\Phi^{-1}(K))$ is compact and $\Phi$ is a map of pairs $(Z_1\times I,(Z_1\setminus L)\times I)\to(Z_2,Z_2\setminus K)$. Therefore $H^*_c(C;\bz/2)\cong H^*_c(C';\bz/2)$. Every manifold is $\bz/2$-orientable, so Poincar\'e duality \cite[Theorem 3.35]{Hatcher} gives $H^q_c(C;\bz/2)\cong H_{\dim C-q}(C;\bz/2)$. As $C$ is connected and nonempty, $\dim C=\max\{q : H^q_c(C;\bz/2)\neq0\}$. The same formula for $C'$ gives $\dim C=\dim C'$. Finally, every map from a compact space to a Hausdorff space is proper, which gives the last assertion.
\end{proof}

\paragraph*{\bf Homotopy links.} We will need the following fact about homotopy links: they are invariant under stratified homotopy equivalences. For a union $A$ of strata of $X$ we use $\ho(X,A)$ and the evaluation $\ev_0\colon\ho(X,A)\to A$ as above. Recall that for compact metric $X$ the compact-open topology on $X^I$ is given by the supremum metric.

\begin{lemma}[Holink transport]\label{lem:holink-transport}
Let $f\colon X\to V$ be a stratified homotopy equivalence with stratified inverse $g$ and stratum preserving homotopies $H\colon gf\simeq\id_X$, $G\colon fg\simeq\id_V$. Let $A\subseteq X$ be a union of strata and $B\subseteq V$ the union of the corresponding strata.
\begin{enumerate}
\item Postcomposition with $f$ defines a homotopy equivalence $f_\#\colon\ho(X,A)\to\ho(V,B)$, and $\ev_0\circ f_\#=f\circ\ev_0$.
\item Let $X_\alpha\subseteq A$ and $X_\beta\not\subseteq A$ be strata such that the evaluations $\ho(X_\alpha\cup X_\beta,X_\alpha)\to X_\alpha$ and $\ho(V_\alpha\cup V_\beta,V_\alpha)\to V_\alpha$ are fibrations. Then for every $x\in X_\alpha$, $f_\#$ restricts to a weak homotopy equivalence from the fiber of $\ho(X_\alpha\cup X_\beta,X_\alpha)\to X_\alpha$ over $x$ to the fiber of $\ho(V_\alpha\cup V_\beta,V_\alpha)\to V_\alpha$ over $f(x)$. In particular it induces a bijection of path components and isomorphisms of the fundamental groups of corresponding components.
\end{enumerate}
\end{lemma}

\begin{proof}
Since $f^{-1}(B)=A$ and $f$ preserves strata, $f\circ\omega\in\ho(V,B)$ for $\omega\in\ho(X,A)$, and postcomposition is continuous in the compact-open topology. The same holds for $g_\#$. The map $(\omega,s)\mapsto H(\omega(\cdot),s)$ is continuous, since its adjoint $(t,\omega,s)\mapsto H(\omega(t),s)$ is continuous ($I$ is compact Hausdorff, so evaluation is continuous). Each $H_s$ preserves strata, so this is a homotopy in $\ho(X,A)$ from $g_\#f_\#$ to the identity. The same argument with $G$ proves (1).

For (2), notice that $f$ restricts to a stratified homotopy equivalence $X_\alpha\cup X_\beta\to V_\alpha\cup V_\beta$, using the restrictions of $g$, $H$ and $G$. By (1), $f_\#$ is a homotopy equivalence between the total spaces of the two evaluations, and it covers the homotopy equivalence $f|\colon X_\alpha\to V_\alpha$. For a fibration, the inclusion of a fiber into the corresponding homotopy fiber is a weak equivalence, and a commutative square whose horizontal maps are weak equivalences induces weak equivalences of homotopy fibers. Hence the map of fibers is a weak equivalence.
\end{proof}

\section{Quasitoric manifolds and their stratification}\label{sec:quasitoric}

We recall the definition and construction of quasitoric manifolds due to Davis and Januszkiewicz~\cite{DavisJan1991}; see also Buchstaber and Panov~\cite{BP2002, BP2015} for further background.

\subsection{Definition and canonical stratification}

Let \(P \subset \mathbb{R}^n\) be an \(n\)-dimensional \emph{simple convex polytope}, meaning a compact intersection of finitely many half-spaces such that precisely \(n\) codimension-one faces (\emph{facets}) meet at each vertex. Every codimension-\(k\) proper face \(F\) of \(P\) is uniquely the intersection \(F = F_1 \cap \cdots \cap F_k\) of \(k\) distinct facets~\cite[p.~82]{Brondsted}. Let \(\operatorname{relint} F\) denote the relative interior of \(F\) in its affine span (written \(\operatorname{int} F\) when the dimension is clear), and for each \(x \in P\), let \(F(x)\) be the unique face containing \(x\) in its relative interior.

Let \(T^n = (S^1)^n\). A \emph{characteristic function} on \(P\) is a map \(\Lambda \) assigning to each facet \(F_{i}\) of \(P\) a circle subgroup \(\Lambda(F_i) \subset T^n\) such that whenever \(F_1 \cap \cdots \cap F_k \neq \emptyset\) for distinct facets, the multiplication map \(\Lambda(F_1) \times \cdots \times \Lambda(F_k) \to T^n\) is injective. This extends to all faces by setting \(\Lambda(P) = \{1\}\) and \(\Lambda (F)=\>\mathrm{Image}\>\bigl(\Lambda (F_{1})\times \cdots \times \Lambda (F_{k})\rightarrow T^{n}\bigr)\) for \(F = F_1 \cap \cdots \cap F_k\). Note that \(\Lambda(F)\) is a \(k\)-dimensional subtorus when \(\operatorname{codim} F = k\), and \(G \subseteq F\) implies \(\Lambda(G) \supseteq \Lambda(F)\).

\begin{example}\label{ex:cpn}
For the \(n\)-simplex \(\Delta ^{n}\) with barycentric coordinates \(x_0, \dots, x_n\), assigning the \(i\)th coordinate circle of \(T^{n}\) to \(\{x_i = 0\}\) (\(1 \le i \le n\)) and the diagonal circle to \(\{x_0 = 0\}\) defines a characteristic function whose associated quasitoric manifold is \(\mathbb{C}P^n\).
\end{example}

The \emph{quasitoric manifold} associated to \((P, \Lambda)\) is the quotient space
\(M=M^{2n}(\Lambda )=(T^{n}\times P)/\!\sim ,\) where \((t, x) \sim (s, y)\) if and only if \(x = y\) and \(ts^{-1} \in \Lambda(F(x))\). The left \(T^{n}\)-action \(g \cdot [t, x] = [gt, x]\) has orbit space \(P\), and we denote the quotient map by \(\pi \colon M \to P\), \(\pi([t, x]) = x\).

To verify that \(M\) is a closed \(2n\)-manifold and identify its local stratification, consider the standard diagonal action of \(T^{n}\) on \(\mathbb{C}^{n}\) restricted to \(\mathbb{R}^n_+ = [0, \infty)^n \subset \mathbb{C}^n\). Under the equivalence \((t, x) \sim (s, y) \iff tx = sy\), the map \((t, x) \mapsto tx\) descends to a homeomorphism \((T^n \times \mathbb{R}^n_+)/\!\sim \;\xrightarrow{\cong}\; \mathbb{C}^n\). 

Let $\mathcal E=\{0,1\}^n$. For each $\varepsilon\in\mathcal{E}$, let 
$$\br^n_{+,\varepsilon} = \{x\in\br^n_+ ~|~ \text{for each $i=1,\dots, n$, $x_i=0$ if and only if $\varepsilon_i = 0$}\}.$$
Note that $\dim\br^n_{+,\varepsilon} = |\varepsilon |$, where $| \varepsilon | = \sum_{i=1}^n \varepsilon_i$. For each $\varepsilon\in\mathcal{E}$, $\br^n_{+,\varepsilon}$ is called the \emph{$\varepsilon$-stratum} of $\br^n_+$.

For $\varepsilon', \varepsilon \in\mathcal{E}$, define $\varepsilon' \leq  \varepsilon$ if and only if $\varepsilon'_i \leq  \varepsilon_i$ for each $i=1,\dots, n$ (this is the coordinatewise partial order on $\mathcal{E}$).
Define
$$\br^n_{+,\leq\varepsilon} = \bigcup\{ \br^n_{+,\varepsilon'} ~|~ \varepsilon'\leq\varepsilon\}.$$
Note that $\br^n_{+,\leq\varepsilon} = \cl (\br^n_{+,\varepsilon})$.

For $\varepsilon', \varepsilon \in\mathcal{E}$, define $\varepsilon' \cdot  \varepsilon\in\mathcal{E}$ by $\varepsilon' \cdot  \varepsilon = (\varepsilon'_1\cdot\varepsilon_1,\dots,\varepsilon'_n\cdot\varepsilon_n)$. Clearly,
$$\br^n_{+,\varepsilon'}\cap\br^n_{+,\varepsilon}=\begin{cases}\br^n_{+,\varepsilon},&\varepsilon'=\varepsilon,\\\varnothing,&\varepsilon'\ne\varepsilon.\end{cases}$$
Likewise,
$$\br^n_{+,\leq\varepsilon'} \cap \br^n_{+,\leq\varepsilon} = \br^n_{+,\leq(\varepsilon'\cdot\varepsilon)}.$$

For each $\varepsilon\in\mathcal{E}$, let
$$T^n_\varepsilon = \{ t\in T^n ~|~ \text{for each $i=1,\dots, n$, $\varepsilon_i= 1$ implies $t_i=1$}\}.$$
Thus, $T^n_\varepsilon$ is one of the standard (product) subtori of $T^n$ of dimension $n-|\varepsilon|$.

For each $x\in\br^n_+\subseteq\bc^n$, it is easy to see that the isotropy subgroup of $T^n$ under the diagonal action $T^n\curvearrowright \bc^n$ is given by $T^n_x= T^n_\varepsilon$, where $\varepsilon$ is the unique element of $\mathcal{E}$ such that $x\in\br^n_{+,\varepsilon}$.

For $\varepsilon', \varepsilon \in\mathcal{E}$, note that 
$$\text{Image} (T^n_{\varepsilon'}\times T^n_\varepsilon \to T^n) = T^n_{\varepsilon'\cdot\varepsilon}.$$
 
We now construct charts of $P$ near its vertices. Let $v$ be a vertex, and let $F_1,\ldots,F_n$ be the facets through $v$. Affine facet coordinates send $v$ to $0$ and identify its tangent cone with $\br_+^n$. In these coordinates write
\[
 P=\{y\in\br_+^n:a_j(y)\leq b_j\ (1\leq j\leq m)\},\qquad b_j>0,
\]
where the displayed inequalities are those for facets not containing $v$. Set
\[
\rho(y)=\max\bigl(0,a_1(y)/b_1,\ldots,a_m(y)/b_m\bigr).
\]
Then $P=\{\rho\leq1\}\cap\br_+^n$, while the open star $U_v$, obtained by deleting all faces not containing $v$, is $U_v=\{\rho<1\}\cap\br_+^n$. Positive homogeneity of $\rho$ gives mutually inverse homeomorphisms
\begin{equation}\label{eq:chart}
h_v(y)=\frac{y}{1+\rho(y)},\qquad h_v^{-1}(x)=\frac{x}{1-\rho(x)}.
\end{equation}
Compose with the inverse affine facet-coordinate map to obtain maps into the original polytope.

Every coordinate has the same zero/nonzero status before and after these maps. Thus
\[
h_v(\br^n_{+,\varepsilon})=\interior F\cap U_v=\interior F
\]
for the corresponding face $F$ containing $v$. The last equality holds because no facet not containing $v$ contains $F$, and hence such a facet cannot meet $\interior F$. For the closed faces, $h_v(\br^n_{+,\leq\varepsilon})=F\cap U_v$.

For the remainder of this section, continue to be given the extended characteristic function $\Lambda$ for $P$, vertex $v$ of $P$, and the quotient map $\pi\co M\to P$ on the associated quasitoric manifold.  For each $i=1,\dots,n$ let $\varepsilon^i\in\mathcal{E}$ be the element such that $|\varepsilon^i|=n-1$ and $\varepsilon^i_i=0$. Thus, coordinate $i$ of $\varepsilon^i$ is $0$ and all the other coordinates are $1$.

For each $i=1,\dots,n$, let $F_i$ be the facet of $P$ containing $v$ such that 
$$h_v(\br^n_{+,\varepsilon^i}) = \interior F_i.$$
Thus, each $\Lambda(F_i)$ is a circle subgroup of $T^n$ such that the natural map $\gamma\co \Lambda(F_1)\times\cdots \times\Lambda(F_n)\to T^n$, given by $\gamma(t_1,\dots,t_n) = t_1\cdots t_n$, is an injection and, hence, an isomorphism.

For each $i=1,\dots,n$, let $\beta_i\co S^1\to \Lambda(F_i)$ be an isomorphism. Define 
$$\alpha\co T^n\to T^n$$
by $\alpha(t_1,\dots,t_n)= \gamma(\beta_1(t_1),\dots,\beta_n(t_n))$. Thus, $\alpha$ is a Lie group isomorphism. Note that for each $i=1,\dots,n$, $\alpha(T^n_{\varepsilon^i}) = \Lambda(F_i)$.

We claim that for each $\varepsilon\in\mathcal{E}$,
$$\alpha(T^n_\varepsilon) = \Lambda(F),$$
where $F$ is the face of $P$ containing $v$ such that $h_v(\br^n_{+,\varepsilon}) = \interior F$. Indeed, let $i_1,\dots,i_k$ be the indices $i$ with $\varepsilon_i=0$. Then $F=F_{i_1}\cap\cdots\cap F_{i_k}$, and $T^n_\varepsilon$ is the product of the coordinate circles $T^n_{\varepsilon^{i_1}},\dots,T^n_{\varepsilon^{i_k}}$. Hence $\alpha(T^n_\varepsilon)$ is the image of $\Lambda(F_{i_1})\times\cdots\times\Lambda(F_{i_k})\to T^n$, which is $\Lambda(F)$ by definition. Consequently, if $x\in\br^n_{+,\varepsilon}$, then
\begin{align*}
 (t,x)\sim(s,x)
 &\Longleftrightarrow ts^{-1}\in T^n_\varepsilon\\
&\Longleftrightarrow\alpha(t)\alpha(s)^{-1}\in\Lambda(F)\\
&\Longleftrightarrow(\alpha(t),h_v(x))\sim(\alpha(s),h_v(x)).
\end{align*}
Both $\alpha\times h_v$ and its inverse descend continuously through the quotient maps. Consequently they induce inverse homeomorphisms in the diagram
\[
\begin{CD}
T^n\times\br^n_+ @>{\alpha\times h_v}>> T^n\times U_v\\
@VVV @VVV\\
(T^n\times\br^n_+)/\sim @>{g}>> \pi^{-1}(U_v).
\end{CD}
\]
The left-hand quotient is $\bc^n$, and the sets $U_v$ cover $P$. This proves the manifold assertion and identifies the local stratification with the coordinate-support stratification of $\bc^n$.

\subsection{Mapping cylinder neighborhoods and local groups}
\label{sec: Quasitoric manifolds are manifold stratified spaces}

In this subsection we construct the stratification of $M(\Lambda)$ by lifting the face stratification of its orbit polytope through the quotient map. We then prove that the resulting stratification makes $M(\Lambda)$ a manifold stratified space. We also describe the compact manifold stratified spaces which are stratified homotopy equivalent to it.

Let $\pi\colon M(\Lambda)\to P$ be the quotient map, and let $P^{\leq k}$ be the union of all faces of dimension at most $k$. The face stratification of $P$ consists of the relative interiors $\operatorname{relint}F$ of its faces. Its lift through $\pi$ is the
partition
\[
\mathcal S_\Lambda=\{S_F:F\text{ is a face of }P\},\qquad S_F:=\pi^{-1}(\operatorname{relint}F).
\]
Thus the strata are defined by the quotient map itself. In particular,
\[
 M_{\leq k}:=\pi^{-1}(P^{\leq k}),\qquad
 M_k:=\coprod_{\dim F=k}S_F.
\]
Here and below $\operatorname{relint}F$ denotes the interior in the affine span of $F$ (so it agrees with the usual interior when $F$ is
full-dimensional).

For a fixed face $F$, the isotropy subgroup of the torus action is constant on $\operatorname{relint}F$ and is precisely $\Lambda(F)$. Equivalently, the equivalence relation defining the quotient $M(\Lambda)=(T^n\times P)/\!\sim$ restricts over $\operatorname{relint}F$ to
\[
(t,u)\sim(s,u)\quad\Longleftrightarrow\quad ts^{-1}\in\Lambda(F).
\]
It follows that the restriction of the quotient map gives a homeomorphism
\begin{equation}\label{eq:stratum}
 S_F\cong
 (T^n/\Lambda(F))\times\operatorname{relint}F
 \cong T^k\times\mathbb R^k,\qquad k=\dim F.
\end{equation}
In particular, each lifted piece is a manifold of dimension $2k$. The frontier relation for this partition is the face-inclusion relation:
\[
S_G\subseteq\overline{S_F} \quad\Longleftrightarrow\quad G\subseteq F.
\]
Consequently the partition is a finite, locally closed stratification satisfying the Frontier Condition. Notice that this conclusion uses the face-compatible isotropy data in the definition of $M(\Lambda)$; it is not a formal property of inverse images under an arbitrary quotient map.

\begin{theorem}\label{thm:quasitoric-stratified}
The quasitoric manifold with strata $S_F$, or with strata $M_k$ grouped by face dimension, is a manifold stratified space in the sense of Section~\ref{sec: manifold stratified spaces}.
\end{theorem}
\begin{proof}
By construction, this is the stratification lifted from the relative interiors of the faces of $P$ under the quotient map $\pi$. The face-inclusion relation established above is exactly the Frontier Condition. For the grouped stratification, it gives $M_j\subseteq\cl(M_k)$ if and only if $j\le k$. Equation~\eqref{eq:stratum} proves the manifold strata property for the face strata, and hence for the grouped strata as well. The local quotient charts from the preceding section show that $M(\Lambda)$ is a second-countable topological manifold; it is compact because it is the quotient of $T^n\times P$. Thus it is compact metrizable, and the stratification is finite.

The local charts constructed in the preceding section are compatible with this lifted partition: in a chart over a vertex, the inverse image of each relative face interior is the image of the corresponding coordinate-support set in $\mathbb C^n$. Since every face has a vertex, these charts cover $M(\Lambda)$ and identify the lifted stratification locally with the standard coordinate-support stratification.

At a point $x\in S_G$, $\dim G=j$, the charts just constructed give a stratified neighborhood
\begin{equation}\label{eq:normal}
 D^{2j}\times D^{2(n-j)},
\end{equation}
with $S_G$ represented by $D^{2j}\times\{0\}$. The normal disk has the coordinate-support stratification inherited from $\bc^{n-j}$. For $j<n$ its link is the compact sphere $S^{2(n-j)-1}$ with that stratification. At a point of the open top stratum the local holink is empty.

For forward tameness, fix $G<F$ and let $P_G$ be orthogonal projection onto the affine hull of $G$. In $S_G\cup S_F$ take the open neighborhood of $S_G$ given by $P_G(u)\in\interior G$, where $u$ is the orbit coordinate. The homotopy
\[
[t,u]\longmapsto [t,(1-s)u+sP_G(u)],\qquad 0\le s\le1,
\]
fixes $S_G$. For $u\in\interior F$ the segment stays in $\interior F$ until its last point, where the stabilizer contains $\Lambda(F)$. The formula therefore descends continuously from the quotient. For the pair $M_j\cup M_k$, choose disjoint open neighborhoods of its finitely many closed subsets $S_G$ of dimension $2j$. Near each $S_G$ discard the closures of the $S_F$ with $\dim F=k$ and $G\not\subset F$, and use the same projection formula on every remaining $S_F$. The pieces $S_G\cup S_F$ are closed in $S_G\cup M_k$, so finite pasting gives the required deformation.

For the normal fibration condition, center the product chart \eqref{eq:normal} at $x=(0,0)$. Small translations of the tangential coordinate at $x$ extend to a continuous family of homeomorphisms of $M$ preserving every face stratum. Indeed, take a smooth bump function supported in the chart and equal to one near $x$. The time-one flow of the tangential vector field obtained by multiplying a small constant vector $v$ by this function carries $x$ to $(v,0)$ and fixes the normal coordinate. Extend the flow by the identity outside the chart. Postcomposition with these homeomorphisms identifies the evaluation fibers over $x$ and $(v,0)$ continuously, with inverse given by the reverse flow. This locally trivializes holink evaluation for each incident pair and for the grouped pair over each $S_G\subset M_j$. The bases are paracompact manifolds, so these bundles are fibrations.

Finally, the shortening and radial deformation described after Proposition~\ref{prop:targetcyl} apply to the entire local holink at $x$. Choose the shortening time on the entire local holink at $x$ by the partition of unity used there. All subsequent formulas are continuous in the normal coordinates and preserve the support at positive times. Their final image lies among the radial paths of one fixed length, parametrized by the compact normal sphere. This gives the required compact domination for both stratifications.
\end{proof}

Now we construct explicit mapping cylinder neighborhoods of the skeleta of a quasitoric manifold, and we compute the local fundamental groups of the corresponding holink evaluations. The following proposition describes the neighborhoods of the skeleta that
we use.

\begin{proposition}\label{prop:targetcyl}
For $1\leq k\leq n$, set $B=M_{\leq k-1}$. There is a mapping cylinder neighborhood of $B$ in $M_{\leq k}$ with frontier
\[
 E_k=\coprod_{\dim F=k} E_F,
 \qquad E_F=(T^n/\Lambda(F))\times\partial F.
\]
In particular $E_F\cong T^k\times S^{k-1}$ is a closed $(2k-1)$-manifold (with the evident interpretation when $k=1$). The neighborhood map is
\[
q_k|_{E_F}:E_F\longrightarrow B, \qquad (\bar t,u)\longmapsto[t,u].
\]
Removing the open mapping cylinder leaves compact components homeomorphic to $T^k\times D^k$.
\end{proposition}
\begin{proof}
Fix $c_F\in\interior F$ and $0<a<1$. Every point of $F\setminus\{c_F\}$ lies uniquely on a radial segment from $c_F$ to $u\in\partial F$. Let
\[
 F_a=c_F+a(F-c_F).
\]
On the cylinder of the map $E_F\to\pi^{-1}(\partial F)$ induced by $q_k$ we define, for $s<1$,
\[
 [\bar t,u,s]\longmapsto
 [t,c_F+(a+(1-a)s)(u-c_F)].
\]
At $s=1$ we use the identity on $\pi^{-1}(\partial F)$. For $s<1$ the polytope coordinate lies in $\interior F$, so its isotropy is exactly $\Lambda(F)$. At $s=1$ the extra identifications are exactly those imposed by $q_k$. This gives a continuous bijection from the compact mapping cylinder to the corresponding closed shell in $\pi^{-1}(F)$, hence a homeomorphism.

The closed shells assemble along the lower skeleton into $\cyl(q_k)$. For each $k$-face the closed core is
\[
K_F=(T^n/\Lambda(F))\times F_a\cong T^k\times D^k.
\]
Its boundary $(T^n/\Lambda(F))\times\partial F_a$ is shared with its shell and has collars on both sides in $S_F$. The complement of the closed cylinder is the union of the interiors of the $K_F$. Removing the open cylinder instead leaves the disjoint union of the closed cores. Since their finite union is closed and disjoint from $B$, its complement is an open neighborhood of $B$ contained in the cylinder.
\end{proof}

We now describe the fibers of the maps $q_k$. If $G<F$ with $\dim G=j$, then
\[
q_k^{-1}(S_G)\cap E_F=(T^n/\Lambda(F))\times\interior G.
\]
Over $S_G=(T^n/\Lambda(G))\times\interior G$, the map is the product of the identity on $\interior G$ and
\[
T^n/\Lambda(F)\longrightarrow T^n/\Lambda(G).
\]
Its kernel is $\Lambda(G)/\Lambda(F)\cong T^{k-j}$. The relevant lattice sequence splits, so this is a trivial torus bundle, after a choice of splitting. Over $S_G$ there is one such component for each $k$-face containing $G$.

Now we compute the local fundamental groups of the holink evaluations of the skeleta of $M$. Let $x\in S_G$, $\dim G=j<k$, and write $d=k-j$. In the chart \eqref{eq:normal} at $x$, the $k$-faces $F$ containing $G$ correspond to the $d$-element sets of normal coordinates, and $S_F$ corresponds to the points whose normal coordinates in that set are nonzero and all others are zero. Hence the part of the normal link of $S_G$ in $M_{\le k}$ which lies in the $k$-stratum has one component for each such $F$, namely, after reordering coordinates,
\[
\{z\in S^{2d-1}:z_1\cdots z_d\ne0\} \cong T^d\times\interior\Delta^{d-1},
\]
where the homeomorphism records the phases and the positive numbers $|z_i|^2$, which sum to $1$. It deformation retracts onto the torus of equal moduli.

The fiber over $x$ of $\ho(S_G\cup S_F,S_G)\to S_G$ consists of the paths in the local holink at $x$ which enter $S_F$. We deform this fiber into the space $R$ of radial paths of a fixed small length in the normal disk of \eqref{eq:normal}, as follows. For each path in the fiber, choose a sufficiently short initial segment lying in the chart \eqref{eq:normal}. The shortening time can be chosen continuously: the sets on which a fixed initial segment stays in the chart are open, and a locally finite partition of unity supplies a positive continuous minorant of admissible times. Reparametrization of this initial segment is a homotopy of the original path in the fiber. We then contract its tangential coordinates to $x$, and we write the remaining normal path as $z(t)$, where $z(0)=0$ and, for $t>0$, its support is fixed. We deform it to the radial path to its endpoint by
\[
z_s(t)=\frac{t}{s+(1-s)t}\,z\bigl(s+(1-s)t\bigr),\qquad t>0, \qquad z_s(0)=0.
\]
At $s=0$ this is $z(t)$; at $s=1$ it is $tz(1)$. It remains in the same coordinate-support stratum for $t>0$. Continuity at $(s,t)=(0,0)$ follows from $\|z(u)\|\to0$ and $t/u\leq1$. Finally, we rescale the nonzero endpoint to a fixed small radius. The resulting homotopy ends in $R$. If the input path already belongs to $R$, shortening changes only its length. The subsequent steps preserve its direction and restore the fixed length. Thus the endpoint map is a retraction onto $R$, and the homotopy makes this retraction a homotopy inverse to the inclusion. Since $R$ is homeomorphic to the component of the normal link displayed above, the fiber has the homotopy type of $T^d$, and its fundamental group is $\bz^{k-j}$.

The fiber over $x$ of $\ho(M_{\le k},M_{\le k-1})\to M_{\le k-1}$ is the disjoint union of these fibers over the $k$-faces $F\supseteq G$. Local fundamental groups are always taken componentwise.

\subsection{Spaces stratified homotopy equivalent to $M$}

We now describe the compact manifold stratified spaces which are stratified homotopy equivalent to a quasitoric manifold $M$. We begin by fixing notation.

\begin{convention}\label{conv:skeleta}
Let $f\colon X\to M$ be a stratified map from a space with a stratification whose strata correspond to the strata $S_F$ of $M$; denote by $X_F$ the stratum corresponding to $S_F$. We call the $X_F$ the \emph{face strata} of $X$. For $0\le j\le n$ set
\[
X_{\le j}=\bigcup_{\dim F\le j}X_F=f^{-1}(M_{\le j}),\qquad X_j=\bigcup_{\dim F=j}X_F=f^{-1}(M_j).
\]
The sets $X_{\le j}$ are closed. Unless stated otherwise, $X$, $M$ and their subspaces carry their face strata. In the proof of the Main Theorem~\ref{main_thm}, the \emph{grouped filtration} $X_{\le0}\subseteq X_{\le1}\subseteq\cdots\subseteq X_{\le n}$, with strata $X_j$, is used only to apply results of Quinn in Section~\ref{sec:source}.
\end{convention}

\begin{lemma}\label{lem:grouping}
Let $f\colon X\to M$ be a stratified homotopy equivalence from a compact manifold stratified space whose strata $X_F$ correspond to the strata $S_F$ of $M$.
\begin{enumerate}
\item If $F\neq F'$ and $\dim F=\dim F'$, then
$X_F\cap\cl(X_{F'})=\varnothing$. Hence the sets $X_F$ with $\dim F=j$ are open and closed in $X_j$.
\item $X_G\subseteq\cl(X_F)$ if and only if $G\subseteq F$.
\item Stratified by the sets $X_0,\ldots,X_n$, the space $X$ is again a manifold stratified space.
\item Let $X'$ be a closed union of strata $X_F$. Then $X'$, with the strata $X_F\subseteq X'$, is a manifold stratified space. With the filtration by the closed sets $X'\cap X_{\le j}$, whose strata are the sets $X'\cap X_j$, the space $X'$ is homotopically stratified in the sense of Quinn, and conditions (3) and (4) of Definition~\ref{def:mss} hold; the Frontier Condition may fail for this filtration.
\end{enumerate}
\end{lemma}

\begin{proof}
If $X_G\cap\cl(X_F)\neq\varnothing$, then the Frontier Condition gives $X_G\subseteq\cl(X_F)$, so $f(X_G)\subseteq\cl(f(X_F))\subseteq\pi^{-1}(F)$. Since $f(X_G)$ is a nonempty subset of $S_G=\pi^{-1}(\interior G)$, the face $F$ meets $\interior G$ and therefore contains $G$. This proves (1) and one direction of (2); it also shows that no point of $X_k$ lies in $\cl(X_G)$ when $\dim G<k$. Conversely, if $G\subsetneq F$, a radial path in $S_G\cup S_F$ starting in $S_G$ is carried by a stratified homotopy inverse $g$ to a path starting in $X_G$ whose restriction to $(0,1]$ lies in $X_F$. Hence $X_G\cap\cl(X_F)\neq\varnothing$, and the Frontier Condition gives $X_G\subseteq\cl(X_F)$.

For (3), the Frontier Condition for the sets $X_j$ follows from (2), since every $j$-face of $P$ lies in a $k$-face for $j<k\le n$. Let $j<k$. A path whose restriction to $(0,1]$ lies in $X_k$ lies in a single $X_F$ there, by (1), and it starts in a single $X_G$. So $\ho(X_j\cup X_k,X_j)$ is the disjoint union of the open and closed subsets $\ho(X_G\cup X_F,X_G)$, and holink evaluation is a fibration. For forward tameness, the sets $X_G$ with $\dim G=j$ are disjoint and closed in $X_j\cup X_k$, so they have disjoint open neighborhoods $O_G$. For each $G$ the tameness deformations of $X_G$ in $X_G\cup X_F$, one for each $X_F\subseteq X_k$, combine to a deformation of a neighborhood of $X_G$ in $X_G\cup X_k$ by finite closed pasting. Indeed the $X_G\cup X_F$ are closed in $X_G\cup X_k$. In each piece take an open deformation neighborhood of $X_G$. Their union is open, since its complement is a finite union of relatively closed subsets of the closed pieces. The deformations agree on $X_G$. (If $G\not\subseteq F$, then $X_G$ is open and closed in $X_G\cup X_F$ by (2), and we use the constant deformation of the neighborhood $X_G$.) Restricting to a smaller neighborhood whose deformation stays in $O_G$ and taking the union over $G$ gives the required deformation of a neighborhood of $X_j$. By (1), the local holink at a point of $X_G$ is the same for both stratifications, and a homotopy which preserves the finer stratification of the local holink preserves the coarser one; this gives condition (3) of Definition~\ref{def:mss}. Condition (4) holds because $X_j$ is a $2j$-manifold by Proposition~\ref{prop:proper-dimension}.

For (4), consider first the face strata of $X'$. The Frontier Condition holds because closures in the closed subset $X'$ are closures in $X$, and conditions (1), (2) and (4) of Definition~\ref{def:mss} concern strata and pairs of strata of $X'$, which are strata and pairs of strata of $X$. The local holink of $X'$ at a point is the subspace of the local holink of $X$ consisting of the paths ending in $X'$. It is closed and a union of strata of the local holink of $X$, so a stratum preserving dominating homotopy for $X$ preserves it, and its intersection with the compact set $C$ is compact. For the grouped filtration of $X'$, the arguments given for (3) apply to the sets $X'\cap X_j$, except the one for the Frontier Condition.
\end{proof}

\begin{corollary}\label{cor:X-strata}
Let $f\colon X\to M$ be a stratified homotopy equivalence from a compact manifold stratified space. Then $X_F$ is a $2k$-manifold whenever $\dim F=k$, and $f$ induces a bijection between the components of $X_F$ and of $S_F$; in particular $X_F$ is connected. The strata of $X$ of dimension at most four are exactly those contained in $X_{\le2}$. If $f$ is injective on a component $C$ of a stratum, then $f(C)$ is the whole corresponding component $S$. In particular, in the situation of the Main Theorem, $f$ maps $Y$ homeomorphically onto the union of the corresponding strata of $M$.
\end{corollary}

\begin{proof}
The first two assertions follow from Proposition~\ref{prop:proper-dimension}, since $S_F\cong T^k\times\br^k$ is a connected $2k$-manifold. If $f$ is injective on $C$, then $f(C)$ is open in $S$ by invariance of domain, and $f(C)=f(\cl C)\cap S$ is closed in $S$ because $f$ maps $\cl C\setminus C$ into other strata; as $S$ is connected, $f(C)=S$.
\end{proof}

\begin{example}\label{ex:noncompact}
Compactness cannot simply be omitted from the Main Theorem. Let $m\geq5$ and let $X=M\times\br^m$ with strata $S\times\br^m$, where $S$ runs over the strata of $M$. 
The four conditions of Definition~\ref{def:mss} are preserved by this product: tameness deformations are multiplied by the identity of $\br^m$; holinks of $X$ are products of holinks of $M$ with path spaces of $\br^m$, so holink evaluations are products of fibrations; and the path-space factor of a local holink is contracted to a constant path by a stratum preserving homotopy. 
The projection $f\colon X\to M$ is a stratified homotopy equivalence, with inverse $x\mapsto(x,0)$ and stratum preserving homotopy $((x,v),s)\mapsto(x,sv)$. Every stratum of $X$ has dimension at least $m\geq5$, so $Y=\varnothing$ satisfies the remaining hypotheses of the Main Theorem. But $X$ is not compact, hence not homeomorphic to $M$. The example also shows that stratum dimensions need not be preserved by stratified homotopy equivalences that are not proper.
\end{example}

\begin{remark}\label{rem:category}
Since $M$ is compact, a proper map $f\colon X\to M$ has compact domain $X=f^{-1}(M)$. Thus a formulation of the Main Theorem with proper maps and proper homotopies is equivalent to the compact one.
\end{remark}

\begin{remark}[Grouped strata]\label{rem:grouped}
Let $X$ be a compact manifold stratified space whose strata $X_0,\dots,X_n$ correspond to the strata $M_0,\dots,M_n$ of Theorem~\ref{thm:quasitoric-stratified}, and let $f\colon X\to M$ be a stratified homotopy equivalence for this correspondence, with inverse $g$ and homotopies $H\colon gf\simeq\id$ and $K\colon fg\simeq\id$. By Proposition~\ref{prop:proper-dimension}, $f$ induces a bijection from the components of $X_j$ to the components of $M_j$, which are the sets $S_F$ with $\dim F=j$. Let $X_F$ be the component corresponding to $S_F$. As in the proof of Proposition~\ref{prop:proper-dimension}, $f(X_F)\subseteq S_F$, $g(S_F)\subseteq X_F$, and the tracks of $H$ and $K$ stay in these sets.

The sets $X_F$ satisfy the Frontier Condition. Let $x\in X_G\cap\cl(X_F)$ with $G\neq F$. Then $f(x)\in S_G\cap\pi^{-1}(F)$, so $F$ meets $\interior G$ and hence contains $G$; thus $\dim G=j<k=\dim F$. Let $h$ be a tameness deformation of a neighborhood of $X_j$ in $X_j\cup X_k$. For $y\in X_F$ close to $x$, the point $h(y,1)$ is close to $h(x,1)=x$, hence lies in $X_G$, which is open in $X_j$; the path $s\mapsto h(y,1-s)$ then lies in $\ho(X_j\cup X_k,X_j)$, starts in $X_G$ and ends in $X_F$. The paths ending in $X_F$ form an open and closed subset of $\ho(X_j\cup X_k,X_j)$, so evaluation restricted to it is again a fibration. By path lifting over the connected manifold $X_G$, every point of $X_G$ is the initial point of such a path, so $X_G\subseteq\cl(X_F)$. Conditions (1)--(4) of Definition~\ref{def:mss} for the sets $X_F$ follow from those for the sets $X_j$ as in the proof of Lemma~\ref{lem:grouping}(3): holinks of pairs $(X_G\cup X_F,X_G)$ are open and closed parts of the holinks of the pairs $(X_j\cup X_k,X_j)$ restricted over $X_G$, tameness deformations restrict to small neighborhoods of $X_G$ in $X_G\cup X_F$, and the local holinks are the same sets for both stratifications. A dominating homotopy which preserves the strata $\{\omega(1)\in X_k\}$ of a local holink also preserves the finer strata $\{\omega(1)\in X_F\}$, since $s\mapsto h_s(\omega)(1)$ is a path in $X_k$ and $X_F$ is open and closed in $X_k$.

Hence $X$ with the strata $X_F$ and $f$ satisfy the hypotheses of the Main Theorem, and a closed union of strata $X_j$ is a closed union of strata $X_F$. Therefore the Main Theorem also holds when $M$ is stratified by the sets $M_0,\dots,M_n$.
\end{remark}

\section{Mapping cylinders and controlled homotopy equivalences}\label{sec:cylinders}

In this section we collect the facts about mapping cylinders and controlled maps that will be used throughout the paper.

\paragraph*{\bf Mapping cylinders.} The {\it mapping cylinder\/} of a map $p\colon K\to L$ is the space
$$\cyl(p) = ((K\times [0,1]) \amalg L)/\{(x,1)\sim p(x)\in L ~|~ x\in K\}$$
with the {\it teardrop topology\/} \cite{HTWW}; that is, the minimal topology such that:
\begin{enumerate}
\item the inclusion $K\times [0,1)\to\cyl(p)$ is an open embedding,
\item the map $c\colon\cyl(p)\to L\times[0,1]$ given by
\[
 c([x,t])=(p(x),t)\quad(t<1),\qquad c([y])=(y,1)
\]
is continuous.
\end{enumerate}
The {\it open mapping cylinder\/} $\ocyl(p)$ is
$\cyl(p)\setminus (K\times\{ 0\})$. If $K$ and $L$ are compact Hausdorff spaces, then the teardrop topology agrees with the quotient topology: the identity from the quotient topology to the teardrop topology is continuous, since both conditions above hold for the quotient topology; the quotient topology is compact; and the teardrop topology is Hausdorff, since points of $K\times[0,1)$ are separated there and all other pairs of points are separated by $c$. If, in addition, $K$ and $L$ are metrizable, then the teardrop topology is second countable, so $\cyl(p)$ is compact metrizable. All mapping cylinders below are of maps between compact metrizable spaces.

\paragraph*{\bf Controlled maps.} Let $B$ be a metric space. A homotopy $h\colon K\times[0,1]\to B$ has \emph{diameter $\le\delta$} if the image of the path $h(x,-)\colon[0,1]\to B$ has diameter $\le\delta$ for every $x\in K$. Fix a \emph{control map} $p\colon K\to B$ from a space $K$ to a metric space $B$, and let $\delta>0$. Let $Z$ be a topological space and $S\subseteq Z$. Two maps $f,g\colon Z\to K$ are called \emph{$\delta$-close} if $d(p\circ f(x),p\circ g(x))\le\delta$ for every $x\in Z$. A homotopy $H\colon Z\times[0,1]\to K$ (rel $S$) is called a \emph{$\delta$-homotopy} (rel $S$) if the homotopy $p\circ H$ has diameter $\le\delta$. When we need to specify the control map, we call it a $p^{-1}(\delta)$-homotopy. A map $f\colon Z\to K$ between spaces with a common subset $S$ is said to be a \emph{$\delta$-homotopy equivalence} (rel $S$) if there exist a map $g\colon K\to Z$, a $(p\circ f)^{-1}(\delta)$-homotopy (rel $S$)
\[
 h\colon Z\times[0,1]\to Z,\qquad gf\simeq1_Z,
\]
and a $p^{-1}(\delta)$-homotopy (rel $S$)
\[
k\colon K\times[0,1]\to K,\qquad fg\simeq1_K.
\]
When we want to specify the control map, we call $f$ a $p^{-1}(\delta)$-homotopy equivalence.

\paragraph*{\bf Level preserving maps of cylinders.} Here we show that a stratified homotopy equivalence of mapping cylinders can be made level preserving near the base, and that the levels of a level preserving map are then controlled homotopy equivalences. For $p\colon N\to B$, let $\cyl_t(p)=N\times\{t\}$ for $t<1$, and let $\cyl_{[a,1]}(p)=(N\times[a,1))\cup B$. On a level, the induced projection $p_t$ is $p_t([x,t])=p(x)$. For a level preserving map $f$, its restriction to height $t$ is denoted $f_t$; we identify each level $N\times\{t\}$, $t<1$, with $N$.

\begin{lemma}\label{lem: stratified to level pres}
Let $p:N\to B$ and $q:N'\to B$ be maps of compact metrizable spaces. Suppose $f:\cyl(p)\to\cyl(q)$ is a stratified homotopy equivalence rel $B$. Then $f$ is stratified homotopic rel $N\times\{0\}\cup B$ to a map $f'$ whose restriction to heights $[1/2,1]$ is level preserving and is a stratified homotopy equivalence rel $B$, with a level preserving stratified homotopy inverse fixing $B$ and level preserving homotopies fixing $B$.
\end{lemma}
\begin{proof}
Off $B$, write
\[
f([x,t])=[a(x,t),r(x,t)],\qquad 0\leq r(x,t)<1.
\]
Choose a continuous $\chi:[0,1]\to[0,1]$ with $\chi(0)=0$ and $\chi(t)=1$ for $t\geq1/2$. Define
\[
H_s([x,t])= [a(x,t),(1-s\chi(t))r(x,t)+s\chi(t)t],\qquad H_s(b)=b.
\]
The new height is less than $1$ when $t<1$, so this homotopy preserves strata and fixes the asserted subsets. If $[x_i,t_i]\to b\in B$, continuity of $f$ gives
\[
r(x_i,t_i)\to1,\qquad q(a(x_i,t_i))\to b.
\]
Also $t_i\to1$. Thus the displayed formula is continuous at $B$, uniformly in $s$. Let $f'=H_1$.

It remains to construct the level preserving inverse data. For a map $u$ fixing $B$ and preserving its complement, let $R(u)$ denote its complete level normalization: keep the first coordinate and replace its height by the input height. We normalize a stratified inverse $g$ as well, and we restrict $R(f)$ and $R(g)$ to $[1/2,1]$.

Normalization need not commute strictly with composition, but it does so up to a level preserving homotopy. Indeed, write $g([y,t])=[b(y,t),s(y,t)]$. The first coordinates of $R(f)R(g)$ and $R(fg)$ are respectively
\[
a(b(y,t),t),\qquad a(b(y,t),s(y,t)).
\]
We interpolate the second argument of $a$ linearly between $t$ and $s(y,t)$, and we keep the output height equal to $t$. This is continuous at $B$: both interpolated heights tend to $1$, and $p(b(y,t))$ tends to the input base point. The same construction treats $R(g)R(f)$.

Finally, we normalize the original inverse homotopies $fg\simeq\id$ and $gf\simeq\id$. Their continuity at $B$, including the homotopy parameter, proves continuity of the normalized homotopies. All output heights now equal the input height, so the homotopies remain in $[1/2,1]$. They give the required inverse data.
\end{proof}

\begin{lemma}\label{lem: level pres to controlled}
Let $p:N\to B$ and $q:N'\to B$ be maps of compact metrizable spaces, and let $f:\cyl(p)\to\cyl(q)$ be level preserving and the identity on $B$. Then for every $\delta>0$ there is $t_0<1$ such that
\[
\sup_{x\in N}d_B(q(f_t(x)),p(x))<\delta \quad\text{for }t_0\leq t<1.
\]
\end{lemma}
\begin{proof}
If not, choose $t_i\to1$ and $x_i\in N$ for which the distance is at least $\delta$. Pass to a subsequence $x_i\to x$. Then
\[
 [x_i,t_i]\to p(x),\qquad f([x_i,t_i])\to p(x),
\]
since $f|_B=\id$. The continuous cylinder projection to $B$ gives $q(f_{t_i}(x_i))\to p(x)$, whereas $p(x_i)\to p(x)$. This is a contradiction.
\end{proof}

The same proof applies to maps defined only on $\cyl_{[a,1]}(p)$, to a compact family of level preserving maps fixing $B$, with the supremum also taken over the family, and to maps $\cyl(p)\to\cyl(p)$, $\cyl(q)\to\cyl(p)$ and $\cyl(q)\to\cyl(q)$.

\begin{corollary}\label{cor:controlled-slices}
Let $p\colon N\to B$ and $q\colon N'\to B$ be maps of compact metrizable spaces, let $0\le a<1$, and let $f\colon\cyl_{[a,1]}(p)\to\cyl_{[a,1]}(q)$ be level preserving and the identity on $B$. Suppose that $g\colon\cyl_{[a,1]}(q)\to\cyl_{[a,1]}(p)$ and homotopies $H\colon gf\simeq\id$ and $K\colon fg\simeq\id$ are level preserving and fix $B$. Then for every $\delta>0$ there is $t_0<1$ such that for $t_0\le t<1$ we have $\sup_xd_B(q(f_t(x)),p(x))<\delta$, and $f_t$ is a $q^{-1}(\delta)$-homotopy equivalence with inverse $g_t$ and homotopies $H_t$ and $K_t$.
\end{corollary}

\begin{proof}
Apply Lemma~\ref{lem: level pres to controlled}, in the form just described, to $f$ and to the families $H_s$ and $K_s$, $s\in I$, with $\delta/4$. For $t$ close to $1$, all $x\in N$, $y\in N'$ and $s\in I$, this gives $d(qf_t(x),p(x))<\delta/4$, $d(pH_{s,t}(x),p(x))<\delta/4$ and $d(qK_{s,t}(y),q(y))<\delta/4$. Hence $d(qf_tH_{s,t}(x),p(x))<\delta/2$, so the tracks of $qf_tH_t$ have diameter less than $\delta$, and the tracks of $qK_t$ have diameter less than $\delta/2$.
\end{proof}

\section{Stratified homotopy extension}\label{sec:SHEP}

In this section we prove a stratified homotopy extension theorem. It is used in Section~\ref{sec:germs} to construct stratified homotopy inverses rel the lower skeleton, and in Section~\ref{sec:proof} to extend homotopies from the skeleta. In this section and in Section~\ref{sec:germs} we use the following conventions. A \emph{stratified space} is a metric space with a stratification with finitely many strata, and we write $S(x)$ for the stratum containing $x$. A closed union of strata is a \emph{pure} subset. A map $g\colon D\to T$ of stratified spaces is \emph{stratified} if it maps each stratum into a stratum; when a bijection between the strata of $D$ and $T$ is fixed, as in Definition~\ref{def:equivalence}, it is required to map each stratum into the corresponding one. A homotopy $G\colon Z\times I\to T$ is \emph{stratum preserving along $I$} if each set $G(\{z\}\times I)$ lies in a single stratum. In the applications, $X$, $M$ and their subspaces carry their face strata (Convention~\ref{conv:skeleta}), and a mapping cylinder neighborhood $U$ of a pure subset $A$ carries the strata of $A$ together with the intersections of $U$ with the remaining strata.

\begin{definition}\label{def:nsp}
Let $D_0$ be a pure subset of a stratified space $D$. A \emph{nearly stratum preserving deformation retraction} of a neighborhood $N_0$ of $D_0$ is a map $R\colon N_0\times I\to D$ such that $R_0$ is the inclusion, $R_t|_{D_0}=\id$ for all $t$, $R_1(N_0)\subseteq D_0$, and $R(x,t)\in S(x)$ for $t<1$.
\end{definition}

We will need the following result of Hughes and Quinn.

\begin{theorem}[Hughes {\cite[Theorem 6.3]{Hughes1999}}; Quinn {\cite[Proposition 3.2]{Quinn1988}}]\label{thm:quinn32}
If $D$ is a homotopically stratified metric space with finitely many strata and $D_0\subseteq D$ is pure, then some open neighborhood of $D_0$ admits a nearly stratum preserving deformation retraction onto $D_0$.
\end{theorem}

In the terminology of \cite[Definition 3.4]{Hughes1999}, the theorem says that $D_0$ is stratified forward tame in $D$; a deformation of a neighborhood restricts to one of its interior. For a closed union of components of strata in Quinn's filtered setting, the corresponding conclusion holds when the strata are locally path connected. This qualification to \cite[Proposition~3.2]{Quinn1988} is explained in \cite[Section~10]{Hughes1999}. It holds for the manifold strata used below.

For a mapping cylinder $\cyl(p)$, $p\colon N\to A$, with the teardrop topology, the map $R([x,t],s)=[x,(1-s)t+s]$, $R(a,s)=a$, is a nearly stratum preserving deformation retraction of all of $\cyl(p)$ onto $A$, provided the strata of $\cyl(p)\setminus A=N\times[0,1)$ have the form $N'\times[0,1)$ for unions $N'$ of components of $N$. This holds for all mapping cylinders used below.

Let $T$ be a stratified space and $T_0\subseteq T$ a pure subset. Let $\hos(T,T_0)\subseteq T^I$ be the space of paths $\omega$ with $\omega(0)\in T_0$ and $\omega((0,1])$ contained in a single stratum of $T$ disjoint from $T_0$, with the compact-open topology. It is stratified according to the stratum containing $\omega((0,1])$, equivalently according to the stratum of $\omega(1)$. The main tool of this section is the following theorem of Hughes.

\begin{theorem}[Hughes {\cite[Corollary 6.2(2)]{Hughes1999}}]\label{thm:hughes}
Let $T$ be a homotopically stratified metric space with finitely many strata, and let $T_0\subseteq T$ be a closed union of strata. Then $\ev_0\colon\hos(T,T_0)\to T_0$ is a stratified fibration: for every space $Z$, every map $\widehat\omega\colon Z\to\hos(T,T_0)$ and every homotopy $\widehat G\colon Z\times I\to T_0$ which is stratum preserving along $I$ and satisfies $\widehat G_0=\ev_0\circ\widehat\omega$, there is $\Omega\colon Z\times I\to\hos(T,T_0)$ with $\ev_0\circ\Omega=\widehat G$, $\Omega_0=\widehat\omega$, and each $\Omega(\{z\}\times I)$ contained in a single stratum of $\hos(T,T_0)$.
\end{theorem}

\begin{remark}
Hughes' definition of a homotopically stratified space includes the Frontier Condition \cite[Definition 3.3]{Hughes1999}, as in Section~\ref{sec: manifold stratified spaces}. The grouped stratification of $X'$ in Proposition~\ref{prop:source-neighborhood} need not satisfy it, which is why the face strata are used in this section and in Section~\ref{sec:germs}. Theorem~\ref{thm:hughes} is applied below with $T=M$ (Corollary~\ref{cor:extension}), which is a manifold stratified space by Theorem~\ref{thm:quasitoric-stratified}, and, through Theorem~\ref{thm:relB}, with $T$ one of the compact manifold stratified spaces $X$, $V$ of Convention~\ref{conv:nbhd} (Corollary~\ref{cor:a}). The requirement that $\widehat G$ be stratum preserving along $I$ cannot be dropped when $T_0$ has more than one stratum, since the fibers over different strata of $T_0$ need not be homotopy equivalent.
\end{remark}

\subsection{The extension theorem}

We can now state and prove the extension theorem.

\begin{theorem}\label{thm:SHEP}
Assume:
\begin{enumerate}
\item $D$ is a stratified space, $D_0\subseteq D$ is pure, and $R\colon N_0\times I\to D$ is a nearly stratum preserving deformation retraction of an open neighborhood $N_0$ of $D_0$;
\item $T$ is a homotopically stratified metric space with finitely many strata and $T_0\subseteq T$ is a closed union of strata;
\item $g\colon D\to T$ is stratified and $g^{-1}(T_0)=D_0$;
\item $Y\subseteq D$ is closed, $G\colon D_0\times I\to T_0$ is stratum preserving along $I$, $G_0=g|_{D_0}$, and $G(z,s)=g(z)$ for
$z\in D_0\cap Y$.
\end{enumerate}
Then for every neighborhood $N_1$ of $D_0$ there is a homotopy $\widetilde G\colon D\times I\to T$, stratum preserving along $I$, with $\widetilde G_0=g$, $\widetilde G|_{D_0\times I}=G$, and $\widetilde G(x,s)=g(x)$ whenever $x\in Y$ or $x\notin N_1$.
\end{theorem}

\begin{proof}
We may assume that $N_1$ is open and $\cl(N_1)\subseteq N_0$. Set $Z'=N_0\setminus D_0$.

\emph{Step 1: paths.} For $x\in Z'$ let $\alpha_x(u)=g(R(x,1-u))$, $u\in I$. Then $\alpha_x(0)=g(R(x,1))\in g(D_0)\subseteq T_0$ and $\alpha_x(1)=g(x)$. For $u>0$ we have $R(x,1-u)\in S(x)$, and $S(x)$ is disjoint from $D_0$ because $D_0$ is a union of strata and $x\notin D_0$. Since $g$ is stratified, $g(S(x))$ lies in one stratum $\Sigma_x$ of $T$; as $g(x)\in\Sigma_x$ and $g(x)\notin T_0$, and $T_0$ is a union of strata, $\Sigma_x\cap T_0=\varnothing$. Hence $\alpha_x\in\hos(T,T_0)$, with $\alpha_x((0,1])\subseteq\Sigma_x$. The map $x\mapsto\alpha_x$ is continuous. Let $t(x)=\min\{1,d(x,D_0)\}>0$ and $\omega_x(u)=\alpha_x(\min\{u/t(x),1\})$. Then $x\mapsto\omega_x$ is a continuous map $Z'\to\hos(T,T_0)$, $\omega_x((0,1])\subseteq\Sigma_x$, and $\omega_x(u)=g(x)$ for $u\geq t(x)$.

\emph{Step 2: lifting.} Define $\widehat G(x,s)=G(R(x,1),s)$ for $(x,s)\in Z'\times I$. It takes values in $T_0$, is stratum preserving along $I$, and $\widehat G(x,0)=g(R(x,1))=\omega_x(0)$. By Theorem~\ref{thm:hughes} there is $\Omega\colon Z'\times I\to\hos(T,T_0)$ with $\Omega(x,s)(0)=\widehat G(x,s)$, $\Omega(x,0)=\omega_x$, and $\Omega(x,s)((0,1])\subseteq\Sigma_x$ for all $s$.

\emph{Step 3: short times.} Let
\[
\varepsilon(x)=2\max_{u\in I}d(\alpha_x(u),\alpha_x(0))+t(x),
\]
a positive continuous function on $Z'$. If $x_m\to z\in D_0$, then $R(x_m,\cdot)\to R(z,\cdot)\equiv z$ uniformly on $I$, so $\varepsilon(x_m)\to0$. Let $m(x,s,\tau)=\max_{0\le u\le\tau}d(\Omega(x,s)(u),\Omega(x,s)(0))$; it is continuous on $Z'\times I\times[0,1]$ and nondecreasing in $\tau$. The set $O=\{(x,s,\tau):\tau>0,\ m(x,s,\tau)<\varepsilon(x)\}$ is open, each slice $O_{x,s}=\{\tau:(x,s,\tau)\in O\}$ is a nonempty interval with left endpoint $0$, and $t(x)\in O_{x,0}$ because $m(x,0,t(x))=\max_ud(\alpha_x(u),\alpha_x(0))<\varepsilon(x)$.

We claim there is a continuous $\tau\colon Z'\times I\to(0,1]$ with $\tau(x,s)\in O_{x,s}$ and $\tau(x,0)=t(x)$. Each point of the metrizable, hence paracompact, space $Z'\times I$ has a neighborhood on which some fixed $\tau_\alpha>0$ is admissible. A partition of unity combines these into a continuous $\tau_2>0$ which is admissible, because a convex combination of admissible values is at most the largest of them and $O_{x,s}$ is an initial interval. Next, $\{(x,s):(x,s,t(x))\in O\}$ is an open set containing $Z'\times\{0\}$. By the tube lemma and a partition of unity there is a continuous $\sigma\colon Z'\to(0,1]$ with $(x,s,t(x))\in O$ for $s\le\sigma(x)$. Let $c\colon[0,\infty)\to[0,1]$ be continuous with $c(0)=1$ and $c=0$ on $[1,\infty)$, and set
\[
\tau(x,s)=c\bigl(s/\sigma(x)\bigr)\,t(x)+\bigl(1-c(s/\sigma(x))\bigr)\,\tau_2(x,s).
\]
For $s\le\sigma(x)$ this lies between two admissible values, and for $s\ge\sigma(x)$ it equals $\tau_2(x,s)$. Thus $\tau$ is admissible, and $\tau(x,0)=t(x)$.

\emph{Step 4: the homotopy near $D_0$.} Set
$\beta(x)=d(x,Y)/\bigl(d(x,Y)+d(x,D_0)\bigr)$ on $Z'$, and $\beta\equiv1$ if $Y=\varnothing$. This is continuous because $d(x,D_0)>0$ on $Z'$, it vanishes on $Y\cap Z'$, and it tends to $1$ as $x$ approaches a point of $D_0\setminus Y$. Define $G'$ on $N_0\times I$ by
\[
G'(x,s)=\Omega\bigl(x,s\beta(x)\bigr)\bigl(\tau(x,s\beta(x))\bigr) \quad(x\in Z'),\qquad G'(z,s)=G(z,s)\quad(z\in D_0).
\]
For $x\in Z'$ we have $G'(x,0)=\omega_x(t(x))=g(x)$; if moreover $x\in Y$ then $G'(x,s)=g(x)$ for all $s$. Since $\tau>0$, $G'(x,s)\in\Sigma_x=S(g(x))$. By admissibility,
\begin{equation}\label{eq:close}
d\Bigl(G'(x,s),\,G\bigl(R(x,1),s\beta(x)\bigr)\Bigr)<\varepsilon(x).
\end{equation}
$G'$ is continuous on $Z'\times I$. Let $(x_m,s_m)\to(z,s)$ with $z\in D_0$ and $x_m\in Z'$. If $z\notin Y$, then $\beta(x_m)\to1$ and $R(x_m,1)\to z$, so $G(R(x_m,1),s_m\beta(x_m))\to G(z,s)$. If $z\in Y$, then $G(z,\cdot)\equiv g(z)$, and $G(R(x_m,1),\cdot)\to G(z,\cdot)$ uniformly on $I$, so $G(R(x_m,1),s_m\beta(x_m))\to g(z)=G(z,s)$. In both cases \eqref{eq:close} and $\varepsilon(x_m)\to0$ give $G'(x_m,s_m)\to G(z,s)$. Hence $G'$ is continuous on $N_0\times I$.

\emph{Step 5: cutoff.} Let $\mu\colon D\to[0,1]$ be continuous, with $\mu=1$ on $D_0$ and $\mu=0$ outside $N_1$. Set $\widetilde G(x,s)=G'(x,\mu(x)s)$ for $x\in N_0$ and $\widetilde G(x,s)=g(x)$ for $x\in D\setminus\cl(N_1)$. These open sets cover $D$, and on their intersection $\mu=0$, so both formulas give $g(x)$. Hence $\widetilde G$ is continuous. It is stratum preserving along $I$, starts at $g$, restricts to $G$ on $D_0\times I$ because $\mu=1$ there, and is constant on $Y$ and outside $N_1$. That completes the proof.
\end{proof}

\begin{remark}
When $D=T$, $D_0=T_0$, $g=\id_D$, $Y=\varnothing$ and $N_1=D$, Theorem~\ref{thm:SHEP} is Hughes' stratum preserving deformation extension theorem \cite[Corollary 6.4]{Hughes1999}. We need the version for a stratified map $g$, rel a closed set $Y$, and supported in $N_1$, and therefore give a complete proof.
\end{remark}

\begin{corollary}\label{cor:extension}
Let $f\colon X\to M$ be a stratified map from a compact manifold stratified space whose strata $X_F$ correspond to the strata $S_F$ of $M$ (Convention~\ref{conv:skeleta}), let $0\le k\le n$, and let $Y\subseteq X$ be a closed union of strata. Let $J$ be a homotopy of $f|_{X_{\le k}\cup Y}$ which is stratum preserving along $I$ and constant on $Y$. Then $J$ extends to a homotopy of $f$ which is stratum preserving along $I$ and constant on $Y$.
\end{corollary}

\begin{proof}
The set $X_{\le k}=f^{-1}(M_{\le k})$ is a closed union of strata. Apply Theorem~\ref{thm:SHEP} with $D=X$, $D_0=X_{\le k}$, $R$ given by Theorem~\ref{thm:quinn32} (a manifold stratified space is a homotopically stratified metric space), $T=M$, $T_0=M_{\le k}$, $g=f$, $N_1=X$, and $G=J|_{X_{\le k}\times I}$. Since $J$ starts at $f$ and is stratum preserving along $I$, $G$ takes values in $M_{\le k}$; condition (4) holds because $J$ is constant on $Y$. The resulting homotopy agrees with $J$ on $X_{\le k}$, and it is constant on $Y$, where $J$ is constant.
\end{proof}

\subsection{Neighborhoods in the source}\label{sec:source}

In this subsection we show that the lower skeleta of the source have mapping cylinder neighborhoods. Their frontiers need not be manifolds, and this is not needed in the sequel. The main tool is Quinn's existence theorem~\cite[Theorem 1.7]{Quinn1988}, whose obstruction vanishes because the local fundamental groups are free abelian.

We first recall the lower $K$-theory of free abelian groups. For every $d\geq0$,
\begin{equation}\label{eq:K}
 \widetilde K_0(\bz[\bz^d])=0,\qquad
 K_{-a}(\bz[\bz^d])=0\ (a>0),\qquad
 \Wh(\bz^d)=0.
\end{equation}
Indeed $\bz[\bz^d]=\bz[t_1^{\pm1},\ldots,t_d^{\pm1}]$ is regular Noetherian, so its negative $K$-groups vanish. Repeated Laurent polynomial splitting gives $K_0\cong\bz$, generated by the free module of rank one, and $K_1\cong\bz/2\oplus\bz^d$, generated by the units $-1,t_1,\ldots,t_d$. Hence the reduced group $\widetilde K_0$ vanishes, and quotienting $K_1$ by the units $\pm g$, $g\in\bz^d$, gives the Whitehead-group assertion. See \cite[Chapter III, Sections 3--4]{Weibel}. Note that the unreduced group $K_0(\bz[\bz^d])\cong\bz$ does not vanish.

We now recall the group which contains Quinn's obstruction. Let $X$ be a manifold homotopically stratified set in the sense of \cite{Quinn1988}, filtered by skeleta $X^i$. The invariant of \cite[Theorem 1.7]{Quinn1988} for the pair $(X^i,X^{i-1})$ lies in $H^{\mathrm{lf}}_0(B;\mathcal S(e))$, where $B=X^{i-1}$, $e\colon\ho(X^i,X^{i-1})\to B$ is holink evaluation, and $\mathcal S(e)$ is a spectral cosheaf over $B$. Its homotopy groups at $x\in B$ are $\Wh(\pi_1e^{-1}(x))$ in degree $1$, $\widetilde K_0(\bz[\pi_1e^{-1}(x)])$ in degree $0$ and $K_b(\bz[\pi_1e^{-1}(x)])$ in degrees $b<0$, where the groups are formed componentwise, as direct sums over the path components of the fiber $e^{-1}(x)$. That the reduced group $\widetilde K_0$ is the relevant one in degree $0$ is explained in \cite[Sections 2.3, 2.10 and 4.4]{Quinn2002}. There is a spectral sequence (compare the proof of \cite[Corollary 1.9]{Quinn1988})
\[
E^2_{a,b}=H^{\mathrm{lf}}_a(B;\pi_b\mathcal S(e)) \ \Longrightarrow\ H^{\mathrm{lf}}_{a+b}(B;\mathcal S(e)).
\]
If every component of every fiber of $e$ has free abelian fundamental group, \eqref{eq:K} gives $\pi_b\mathcal S(e)=0$ for all $b\leq0$. Every term of total degree $0$ therefore vanishes: $a\geq0$ forces $b=-a\leq0$. If $B$ is finite dimensional, only finitely many columns are nonzero and the spectral sequence converges, so
\begin{equation}\label{eq:obstruction}
H^{\mathrm{lf}}_0(B;\mathcal S(e))=0.
\end{equation}

We can now construct the neighborhoods in the source. We first transport the local data from $M$ to $X$.

\begin{corollary}[Local data at every stage]\label{cor:source-stage} Let $f\colon X\to M$ be a stratified homotopy equivalence from a compact manifold stratified space, and let $3\leq k\leq n$. Let $X'$ be the union of $X_{\le k-1}$ and some of the strata $X_F$ with $\dim F=k$, and let $x\in X_G$, $\dim G=j<k$. The fiber of $\ho(X_{\le k},X_{\le k-1})\to X_{\le k-1}$ over $x$ has one path component for each $k$-face $F\supseteq G$, consisting of the paths which enter $X_F$; each is weakly homotopy equivalent to $T^{k-j}$, so its fundamental group is $\bz^{k-j}$. The fiber of $\ho(X',X_{\le k-1})\to X_{\le k-1}$ over $x$ consists of the components indexed by the faces $F$ with $X_F\subseteq X'$. If $f|_{X_{\le k-1}}$ is a homeomorphism, then $f_\#$ is a map of holink evaluations over this homeomorphism which is a weak equivalence on every fiber.
\end{corollary}
\begin{proof}
Since $X_{\le k}\setminus X_{\le k-1}=X_k$, a path in the fiber over $x$ lies in $X_k$ on $(0,1]$, hence in a single stratum $X_F$, and then $G\subseteq F$ by Lemma~\ref{lem:grouping}(2). So the fiber is the disjoint union, over the $k$-faces $F\supseteq G$, of the fibers over $x$ of $\ho(X_G\cup X_F,X_G)\to X_G$, each open and closed in it; the same holds in $M$. These evaluations are fibrations by condition (2) of Definition~\ref{def:mss}, and $f$ restricts to a stratified homotopy equivalence $X_{\le k}\to M_{\le k}$. By Lemma~\ref{lem:holink-transport}(2), applied to the pairs $(X_G,X_F)$ and $(S_G,S_F)$, the fibers over $x$ and $f(x)$ are weakly equivalent, compatibly with these decompositions. The corresponding fibers in $M$ were computed following Proposition~\ref{prop:targetcyl}. For each $k$-face $F\supseteq G$ the paths entering $S_F$ form one component, homotopy equivalent to $T^{k-j}$. This gives the description for $X_{\le k}$, and for $X'$ we keep the components indexed by the faces $F$ with $X_F\subseteq X'$. The last statement is Lemma~\ref{lem:holink-transport}(2) applied in the same way.
\end{proof}

\begin{proposition}[Source neighborhoods]\label{prop:source-neighborhood}
Let $f\colon X\to M$ be a stratified homotopy equivalence from a compact manifold stratified space, let $3\le k\le n$, and let $X'$ be the union of $X_{\le k-1}$ and some of the strata $X_F$ with $\dim F=k$. Then $X_{\le k-1}$ has a mapping cylinder neighborhood $\cyl(p)$, $p\colon N\to X_{\le k-1}$, in $X'$, where $N$ is a compact metrizable space and $N\times(0,1)$ is open in $X'$; in particular $N\times(0,1)$ is a $2k$-manifold without boundary.
\end{proposition}

\begin{proof}
If $X'=X_{\le k-1}$, take $N=\varnothing$ and the unique map $N\to X_{\le k-1}$. Its cylinder is the whole base. Assume now that a $k$-face stratum is present. We use the grouped filtration of $X'$ by the sets $X'\cap X_{\le j}$. By Lemma~\ref{lem:grouping}(4) and Corollary~\ref{cor:X-strata}, $X'$ is a locally compact metric space which is homotopically stratified in the sense of Quinn, whose strata $X'\cap X_j$ are $2j$-manifolds without boundary, and whose local holinks are compactly dominated. So $X'$ is a manifold homotopically stratified set in the sense of~\cite{Quinn1988}, with empty boundary. Its strata have even dimensions, so in the dimension-indexed notation of~\cite{Quinn1988} the space $X'$ is its own $2k$-skeleton and $X_{\le k-1}$ is its $(2k-1)$-skeleton. By \cite[Proposition 3.2]{Quinn1988}, holink evaluation $\ho(X',X_{\le k-1})\to X_{\le k-1}$ is a stratified system of fibrations in the sense of \cite[p.~420]{Quinna}. 
By Corollary~\ref{cor:source-stage}, every component of each of its fibers has fundamental group $\bz^{k-j}$ for some $j<k$. The base $X_{\le k-1}$ is a compact finite union of manifolds of dimension at most $2k-2$, hence finite dimensional. By \eqref{eq:K} and the argument leading to \eqref{eq:obstruction}, the group containing the invariant of \cite[Theorem 1.7]{Quinn1988} vanishes. 
Since $2k>5$, that theorem gives a closed neighborhood $U$ of $X_{\le k-1}$ in $X'$ and a homeomorphism from a mapping cylinder $\cyl(\varphi)$ onto $U$ which is the identity on $X_{\le k-1}$; here $\varphi$ has compact domain because $U$ is compact. Write $\varphi\colon Z\to X_{\le k-1}$ and let $\Theta$ be this homeomorphism. The sets $\Theta(Z\times(a,1)\cup X_{\le k-1})$, $a<1$, are open in $U$ and form a neighborhood basis of $X_{\le k-1}$ in $U$, by compactness of $Z$ and the definition of the teardrop topology (compare Lemma~\ref{lem:push-in}). 
Since the interior of $U$ contains $X_{\le k-1}$, some open tail of heights $(a_0,1]$ lies in it and is open in $X'$. Truncate at a height $a_1$ with $a_0<a_1<1$. The new outer level has a product neighborhood on both sides in the original open tail. After rescaling $[a_1,1]$ to $[0,1]$, we may assume that $\Theta(Z\times(0,1)\cup X_{\le k-1})$ is open in $X'$. Set $N=Z$ and $p=\varphi$. Then $N$ is compact metrizable, and $N\times(0,1)$ is homeomorphic to an open subset of the $2k$-manifold $X'\setminus X_{\le k-1}$.
\end{proof}

\section{Neighborhood germs}\label{sec:germs}

In this section we show that, after a stratified homotopy, the map $f$ restricts to a stratified homotopy equivalence rel the lower skeleton between mapping cylinder neighborhoods of the lower skeleta. We work in the following setting.

\begin{convention}[Neighborhood setting]\label{conv:nbhd} $X$ and $V$ are compact manifold stratified spaces, $A\subset X$ and $B\subset V$ are closed unions of strata, and $X\setminus A$, $V\setminus B$ are manifolds, each the disjoint union of corresponding strata that are open and closed in it. $f\colon X\to V$ is a stratified homotopy equivalence with $f^{-1}(B)=A$ such that $f|_A\colon A\to B$ is a homeomorphism; we use it to identify $A$ with $B$. 
Finally $U=\cyl(p)$, $p\colon N\to A$, and $V'=\cyl(q)$, $q\colon N'\to B$, are mapping cylinder neighborhoods in the sense of \cite[Definition 2.1]{Quinn2002}, with frontiers $N=N\times\{0\}$ and $N'$. 
The spaces $N$ and $N'$ are compact metrizable; they are not assumed to be manifolds. For $0\leq a<1$ set $U_a=\cyl_{[a,1]}(p)$ and $V'_a=\cyl_{[a,1]}(q)$. The strata of $U$ are the strata of $A$ and the sets $U\cap X_\beta$ for the strata $X_\beta\subseteq X\setminus A$, and similarly for $V'$.
\end{convention}

In the induction, $X=X_{\le k}$ and $V=M_{\le k}$ with their face strata, $A=X_{\le k-1}$, $B=M_{\le k-1}$ and $q=q_k$.

\begin{lemma}[Pushing into the target neighborhood]\label{lem:push-in}
In the neighborhood setting, let $b<1$. There is a stratified homotopy of $f$, rel $A\cup(X\setminus\ocyl(p))$, to a map $f'$ with $f'(U_{1/4})\subseteq V'_b$. The set $U_{1/4}$ is again a mapping cylinder neighborhood of $A$.
\end{lemma}

\begin{proof}
We first show that the sets $U_a$, $a<1$, form a neighborhood basis of $A$ in $X$. Indeed, $\{[x,t]:t>a\}\cup A$ is open in $U$, since its complement $N\times[0,a]$ is compact, and $U$ is a neighborhood of $A$. 
Conversely, if $W\supseteq A$ is open and $[x_m,t_m]\notin W$ with $t_m\to1$, then after passing to a subsequence $x_m\to x$, and $[x_m,t_m]\to p(x)\in W$ in the teardrop topology, a contradiction. As $V'_b$ is a neighborhood of $B=f(A)$, there is $a<1$ with $f(U_a)\subseteq V'_b$.

Choose homeomorphisms $\lambda_s$ of $[0,1]$, continuous in $s\in I$, fixing $0$ and $1$, with $\lambda_0=\id$ and $\lambda_1(1/4)=a$. Set $\phi_s([x,t])=[x,\lambda_s(t)]$ on $U$ and $\phi_s=\id$ on $(X\setminus U)\cup A$. 
Since $c\phi_s=(\id\times\lambda_s)c$ on $U$ and $\lambda_s(0)=0$, each $\phi_s$ is a stratum preserving homeomorphism of $X$, continuous in $s$. Then $f\circ\phi_s$ is the required homotopy, and $f'(U_{1/4})=f(U_a)\subseteq V'_b$. Finally, $U_{1/4}\cong\cyl(p)$ by an affine change of height.
\end{proof}

We now show that the restriction of $f$ to the neighborhoods is a stratified homotopy equivalence rel the lower stratum. We first prove that a stratified homotopy equivalence which is a homeomorphism on a closed union of strata is a stratified homotopy equivalence rel this union (Theorem~\ref{thm:relB}), and then we cut the resulting inverse and homotopies down to the neighborhoods (Corollary~\ref{cor:a}). 
Recall that stratified maps are taken with respect to a fixed correspondence of strata, so a stratified map $\psi\colon \mathcal V\to \mathcal U$ satisfies $\psi^{-1}(A)=B$ when $A$ and $B$ are corresponding unions of strata. A homotopy is \emph{rel $A$} if it is constant on $A$.

\begin{theorem}\label{thm:relB}
Let $\mathcal U$ and $\mathcal V$ be compact homotopically stratified metric spaces with finitely many strata, and let $A\subseteq \mathcal U$, $B\subseteq \mathcal V$ be corresponding closed unions of strata which admit nearly stratum preserving deformation retractions of open neighborhoods. 
Let $\varphi\colon \mathcal U\to \mathcal V$ be a stratified homotopy equivalence (with stratified inverse and homotopies stratum preserving along $I$) such that $\varphi|_A\colon A\to B$ is a homeomorphism. Then there are a stratified map $\lambda\colon \mathcal V\to \mathcal U$ with $\lambda|_B=(\varphi|_A)^{-1}$ and homotopies $\lambda\varphi\simeq\id_{\mathcal U}$ rel $A$ and $\varphi\lambda\simeq\id_{\mathcal V}$ rel $B$, stratum preserving along $I$.
\end{theorem}

We need the following lemma.

\begin{lemma}\label{lem:key}
Let $W$ be $\mathcal U$ or $\mathcal V$, with $W_0=A$ or $B$ respectively. Let $\theta\colon W\to W$ be a map with $\theta|_{W_0}=\id$, and let $L$ be a homotopy from $\theta$ to $\id_W$, stratum preserving along $I$. Then there is a map $\theta'\colon W\to W$ with $\theta'|_{W_0}=\id$ such that $\theta'\simeq\id_W$, and $\theta'\theta\simeq\id_W$ rel $W_0$, by homotopies stratum preserving along $I$.
\end{lemma}

\begin{proof}
Since $L(w,\cdot)$ lies in the stratum of $L(w,1)=w$, we have $L(w,s)\in S(w)$; in particular $\theta(w)\in S(w)$ and $L$ maps $W_0\times I$ into $W_0$. Set $\ell=L|_{W_0\times I}$, a homotopy from $\id_{W_0}$ to $\id_{W_0}$.

\emph{Step 1.} Apply Theorem~\ref{thm:SHEP} with $D=T=W$, $D_0=T_0=W_0$, $g=\id_W$, $G=\ell$ and $Y=\varnothing$. This gives $\Lambda\colon W\times I\to W$, stratum preserving along $I$, with $\Lambda_0=\id_W$ and $\Lambda|_{W_0\times I}=\ell$. Set $\theta'=\Lambda_1$. Then $\theta'|_{W_0}=\ell_1=\id$ and $\Lambda\colon\id_W\simeq\theta'$.

\emph{Step 2.} Define $\Gamma\colon W\times I\to W$ by
\[
\Gamma(w,s)=\Lambda_1\bigl(L(w,2s)\bigr)\ (s\le\tfrac12),\qquad \Gamma(w,s)=\Lambda(w,2-2s)\ (s\ge\tfrac12).
\]
It is a homotopy from $\theta'\theta$ to $\id_W$. Since $L(w,2s)\in S(w)$ and $\Lambda$ is stratum preserving along $I$, $\Gamma(w,s)\in S(w)$ for all $s$. For $w\in W_0$, using $\Lambda_1|_{W_0}=\id$ and $\Lambda|_{W_0\times I}=\ell$,
\[
\Gamma(w,s)=\ell(w,2s)\ (s\le\tfrac12),\qquad \Gamma(w,s)=\ell(w,2-2s)\ (s\ge\tfrac12).
\]
Define $\Xi\colon W_0\times I\times I\to W_0$ by $\Xi(w,s,r)=\ell(w,2s(1-r))$ for $s\le\frac12$ and $\Xi(w,s,r)=\ell(w,(2-2s)(1-r))$ for $s\ge\frac12$. Then $\Xi(\cdot,\cdot,0)=\Gamma|_{W_0\times I}$, $\Xi(w,s,1)=\ell(w,0)=w$, and $\Xi(w,0,r)=\Xi(w,1,r)=w$. Each set $\Xi(\{(w,s)\}\times I)$ lies in the track of $\ell(w,\cdot)$, hence in $S(w)$.

Apply Theorem~\ref{thm:SHEP} with $D=W\times I$, stratified by the sets $S\times I$; $D_0=W_0\times I$; $R=R^W\times\id_I$, where $R^W$ is the given deformation retraction; $T=W$, $T_0=W_0$; $g=\Gamma$, which is stratified with $\Gamma^{-1}(W_0)=W_0\times I$; $Y=W\times\{0,1\}$; and $G=\Xi$. 
Condition (4) holds because $\Xi$ is constant on $W_0\times\{0,1\}$ and $\Gamma(w,0)=\Gamma(w,1)=w$ for $w\in W_0$. The result is $\widetilde\Gamma\colon W\times I\times I\to W$ with $\widetilde\Gamma(w,s,r)\in S(w)$, $\widetilde\Gamma(\cdot,\cdot,0)=\Gamma$, $\widetilde\Gamma|_{W_0\times I\times I}=\Xi$, and $\widetilde\Gamma$ constant in $r$ on $W\times\{0,1\}$. Then $\Gamma'=\widetilde\Gamma(\cdot,\cdot,1)$ is a homotopy from $\theta'\theta$ to $\id_W$, stratum preserving along $I$, and equal to the identity on $W_0$ at every time.
\end{proof}

\begin{proof}[Proof of Theorem~\ref{thm:relB}]
We identify $B$ with $A$ by $\varphi|_A$. Let $\psi$ be a stratified inverse and $H\colon\psi\varphi\simeq\id_{\mathcal U}$ a homotopy stratum preserving along $I$. Write $\simeq_A$ for homotopy rel $A$ (or rel $B$) through homotopies stratum preserving along $I$. Compositions of stratified maps respect $\simeq_A$.

\emph{Step 1: $\psi$ can be taken to fix $B$.} The homotopy $G(b,s)=H(b,s)$, $b\in B=A$, runs in $A$ from $\psi|_B$ to $\id$ and is stratum preserving along $I$. Theorem~\ref{thm:SHEP}, with $D=\mathcal V$, $D_0=B$, $T=\mathcal U$, $T_0=A$, $g=\psi$ and $Y=\varnothing$, deforms $\psi$, through stratified maps, to $\psi'$ with $\psi'|_B=\id$. We replace $\psi$ by $\psi'$, which is still a stratified homotopy inverse of $\varphi$.

\emph{Step 2: a left inverse rel $A$.} The map $\theta=\psi\varphi$ fixes $A$ and is homotopic to $\id_{\mathcal U}$ by a homotopy stratum preserving along $I$. Lemma~\ref{lem:key} gives $\theta'$ fixing $A$ with $\theta'\theta\simeq_A\id_{\mathcal U}$. Set $\lambda=\theta'\psi$. Then $\lambda|_B=\id$ and $\lambda\varphi\simeq_A\id_{\mathcal U}$. Moreover $\lambda\simeq\psi$ through stratified maps, because $\theta'\simeq\id_{\mathcal U}$.

\emph{Step 3: $\lambda$ is also a right inverse rel $B$.} The map $\hat\theta=\varphi\lambda$ fixes $B$ and is homotopic to $\id_{\mathcal V}$, since $\varphi\lambda\simeq\varphi\psi\simeq\id_{\mathcal V}$. Lemma~\ref{lem:key}, applied in $\mathcal V$, gives $\hat\theta'$ fixing $B$ with $\hat\theta'\varphi\lambda\simeq_B\id_{\mathcal V}$. Thus $\mu=\hat\theta'\varphi$ is a stratified map fixing $A$ with $\mu\lambda\simeq_B\id_{\mathcal V}$. Then
\[
\mu=\mu\circ\id_{\mathcal U}\simeq_A\mu\lambda\varphi\simeq_A\varphi, \qquad\text{so}\qquad \varphi\lambda\simeq_B\mu\lambda\simeq_B\id_{\mathcal V}.
\]
Together with $\lambda\varphi\simeq_A\id_{\mathcal U}$ this proves the theorem.
\end{proof}

\begin{corollary}\label{cor:a}
In the neighborhood setting suppose $f(U)\subseteq V'$. Let $C$ be a union of some of the strata $U\cap X_\beta$, $X_\beta\subseteq X\setminus A$, let $C'$ be the union of the corresponding strata $V'\cap V_\beta$, and suppose that $f$ maps $\cl(C)$ homeomorphically onto $\cl(C')$; the case $C=\varnothing$ is allowed. Then $f|_U\colon U\to V'$ is a stratified homotopy equivalence rel $A$, with a stratified homotopy inverse equal to $f^{-1}$ on $\cl(C')$ and homotopies constant on $\cl(C)$ and $\cl(C')$.
\end{corollary}

\begin{proof}
The spaces $X$ and $V$ are compact manifold stratified spaces, hence homotopically stratified metric spaces with finitely many strata, and by Theorem~\ref{thm:quinn32} the sets $A$ and $B$ admit nearly stratum preserving deformation retractions of open neighborhoods. Hence Theorem~\ref{thm:relB} applies to $f\colon X\to V$. It gives a stratified map $\lambda\colon V\to X$ with $\lambda|_B=(f|_A)^{-1}$ and homotopies $H\colon\lambda f\simeq\id_X$ rel $A$ and $K\colon f\lambda\simeq\id_V$ rel $B$, stratum preserving along $I$.

The sets $U_a$, $a<1$, form a neighborhood basis of $A$ in $X$, and the sets $V'_b$, $b<1$, form a neighborhood basis of $B$ in $V$ (see the proof of Lemma~\ref{lem:push-in}). Since $\lambda(B)=A$, $K$ is constant on $B$ and $I$ is compact, there is $b<1$ with
\[
\lambda(V'_b)\subseteq U,\qquad K(V'_b\times I)\subseteq V'.
\]
In the same way there is $a<1$ with
\[
H(U_a\times I)\subseteq U,\qquad f(U_a)\subseteq V'_b.
\]
For $s\in I$ define $c_s\colon V'\to V'$ and $d_s\colon U\to U$ by
\[
c_s([y,t])=[y,t+sb(1-t)],\qquad d_s([x,t])=[x,t+sa(1-t)],
\]
and by the identity on $B$ and on $A$. These maps are continuous in the teardrop topology, continuous in $s$, and stratum preserving along $I$. Moreover $c_0=\id$, $c_1(V')\subseteq V'_b$ and $c_s(V'_b)\subseteq V'_b$ for all $s$, and similarly for $d_s$ and $U_a$.

Let $U^\flat=U\setminus C$ and $V^\flat=V'\setminus C'$. The strata in $U\setminus A$ are open in $U$, so $U^\flat$ is a closed union of strata of $U$, and similarly for $V^\flat$. Set
\[
g=\lambda c_1\colon V'\to U .
\]
It is a stratified map with $g|_B=(f|_A)^{-1}$. We have the following homotopies, where we use $f(U)\subseteq V'$:
\begin{enumerate}
\item $fg=f\lambda c_1\simeq c_1$ by $(y,s)\mapsto K(c_1(y),s)$, which takes values in $V'$ because $c_1(V')\subseteq V'_b$, and $c_1\simeq\id_{V'}$ by $c_{1-s}$;
\item $gf|_U=\lambda c_1f\simeq\lambda c_1fd_1$ by $\lambda c_1fd_s$, which takes values in $\lambda(V'_b)\subseteq U$;
\item $\lambda c_1fd_1\simeq\lambda fd_1$ by $\lambda c_{1-s}fd_1$, which takes values in $\lambda(V'_b)\subseteq U$ because $fd_1(U)\subseteq f(U_a)\subseteq V'_b$ and $c_s(V'_b)\subseteq V'_b$;
\item $\lambda fd_1\simeq d_1$ by $(x,s)\mapsto H(d_1(x),s)$, which takes values in $U$ because $d_1(U)\subseteq U_a$, and $d_1\simeq\id_U$ by $d_{1-s}$.
\end{enumerate}
All these homotopies are constant on $A$ or on $B$, and their tracks lie in single strata of $X$ or of $V$, hence in single strata of $U$ or of $V'$. In particular $g$ maps $V^\flat$ into $U^\flat$, and the homotopies preserve $U^\flat$ and $V^\flat$. Thus $f$ restricts to a stratified homotopy equivalence $U^\flat\to V^\flat$ rel $A$, with inverse $g|_{V^\flat}$. On $\cl(C')$ use $f^{-1}$ and constant homotopies. Since $C$ is open and closed off $A$ and $C'$ is open and closed off $B$, the two closed source pieces intersect only in $A$, and the two closed target pieces intersect only in $B$. There the inverses agree with $(f|_A)^{-1}$ and the homotopies are constant. Finite closed pasting gives the asserted inverse data.
\end{proof}

\section{Straightening near the lower skeleton}\label{sec:straighten}

In this section we prove Proposition~\ref{prop:straighten}. It deforms a level preserving equivalence of mapping cylinders over $M_{\le k-1}$ to a map which is a homeomorphism near $M_{\le k-1}$. The control map $q_k$ has local fundamental groups $\bz^{k-j}$ whose rank changes from stratum to stratum. 
The controlled surgery exact sequence of~\cite{PQR} requires trivial local fundamental groups, and we know of no controlled surgery sequence which applies to such local groups (compare~\cite{Yamasaki2005}).
Instead we cover $\partial F$, for each $k$-face $F$, by thin regions around its proper faces. Over the region around a face $G$, control over $\pi^{-1}(\partial F)$ agrees, up to an error which tends to zero with the thickness of the region, with control over the base of a trivial $T_G$-bundle whose base is a manifold. 
A fibered controlled rigidity theorem of Farrell and Hsiang applies to such bundles. The regions are treated one at a time, in order of decreasing dimension of $G$, inside slabs $E_F\times J$ of the mapping cylinder. We use slabs, rather than the levels $E_F$, because the theorem of Farrell and Hsiang requires dimension at least six, and $\dim(E_F\times J)=2k\ge6$.

\subsection{Controlled equivalences and the Farrell–Hsiang theorem}

We begin with some elementary facts about controlled equivalences over subsets of the control space.

\begin{definition}\label{def:over}
Let $c\colon V\to Z$ be a map from a space to a metric space. For $Y\subseteq Z$ and $\delta>0$, $Y_\delta$ denotes the open $\delta$-neighborhood of $Y$ in $Z$. 
A homotopy $H\colon W'\times I\to V$ has \emph{$c$-tracks of diameter less than $\delta$} if each path $cH(\{x\}\times I)$ has diameter less than $\delta$. 
A map $f\colon W\to V$ is a \emph{$\delta$-equivalence over $Y$}, with respect to $c$, if there are a map $g\colon c^{-1}(Y)\to W$ and homotopies
\[
\Theta\colon (cf)^{-1}(Y)\times I\to W,\qquad \Xi\colon c^{-1}(Y)\times I\to V,
\]
from $gf$ to the inclusion and from $fg$ to the inclusion, such that all paths $cf\Theta(\{x\}\times I)$ and $c\Xi(\{y\}\times I)$ have diameter less than $\delta$. We call $(g,\Theta,\Xi)$ \emph{data} for $f$ over $Y$. For $S\subseteq V$, the map $f$ is \emph{bijective over $S$} if it restricts to a bijection $f^{-1}(S)\to S$, and a \emph{homeomorphism over $S$} if this restriction is a homeomorphism.
\end{definition}

A $c^{-1}(\delta)$-homotopy equivalence in the sense of Section~\ref{sec:cylinders} is a $\delta'$-equivalence over $Z$ for every $\delta'>\delta$. 
If $V$ is locally compact and Hausdorff, $f$ is proper, and $S$ is open or closed in $V$, then $f$ is a homeomorphism over $S$ as soon as it is bijective over $S$, since the restriction $f^{-1}(S)\to S$ is a proper map to a locally compact Hausdorff space, hence closed.

The following lemma shows that controlled equivalences are stable under homotopies with small tracks.

\begin{lemma}[Perturbation]\label{lem:perturb}
Let $c\colon V\to Z$ be a map to a metric space, let $Y\subseteq Z$ and $\delta,\eta>0$, and let $f_0\colon W\to V$ be a $\delta$-equivalence over $Y_\eta$. 
Let $\Phi\colon W\times I\to V$ be a homotopy from $f_0$ to a map $f_1$ such that every path $c\Phi(\{x\}\times I)$ which meets $Y_{\delta+\eta}$ has diameter less than $\eta$. 
Then $f_1$ is a $(2\delta+4\eta)$-equivalence over $Y$.
\end{lemma}

\begin{proof}
Let $(g,\Theta,\Xi)$ be data for $f_0$ over $Y_\eta$. For $y\in c^{-1}(Y)$ the path $c\Xi(\{y\}\times I)$ joins $cf_0g(y)$ to $c(y)\in Y$, so $cf_0g(y)\in Y_\delta$ and the $\Phi$-track of $g(y)$ has $c$-diameter less than $\eta$. 
Let $\Xi_1(y,\cdot)$ run backwards along the $\Phi$-track of $g(y)$, from $f_1g(y)$ to $f_0g(y)$, and then along $\Xi(y,\cdot)$. Its $c$-image has diameter less than $\delta+\eta$.

Let $x\in W$ with $cf_1(x)\in Y$. The $\Phi$-track of $x$ meets $Y$, so it has $c$-diameter less than $\eta$; in particular $cf_0(x)\in Y_\eta$, and $g$ is defined on the $\Phi$-track of $x$. Let $\Theta_1(x,\cdot)$ run along $g(\Phi(x,\cdot))$ backwards, from $gf_1(x)$ to $gf_0(x)$, and then along $\Theta(x,\cdot)$. If $y'=\Phi(x,r)$, then $c(y')$ lies within $\eta$ of $cf_1(x)$ and $cf_0g(y')$ within $\delta$ of $c(y')$. 
Hence the $\Phi$-track of $g(y')$ meets $Y_{\delta+\eta}$, so it has $c$-diameter less than $\eta$, and $cf_1g(y')$ lies within $\delta+2\eta$ of $cf_1(x)$.
If $x'=\Theta(x,r)$, then $cf_0(x')$ lies within $\delta$ of $cf_0(x)$, which lies within $\eta$ of $cf_1(x)$. Hence the $\Phi$-track of $x'$ has $c$-diameter less than $\eta$, and $cf_1(x')$ lies within $\delta+2\eta$ of $cf_1(x)$. Thus $cf_1\Theta_1(\{x\}\times I)$ has diameter less than $2\delta+4\eta$. 
The maps $\Xi_1$ and $\Theta_1$ are continuous, since they are obtained by concatenating paths which depend continuously on $y$ and $x$.
\end{proof}

The next lemma shows that a controlled equivalence restricts to a controlled equivalence over a closed subset, provided that it is a homeomorphism near the frontier of that subset.

\begin{lemma}[Restriction]\label{lem:restrict}
Let $X^+$ be a metric space, $T'$ a space, and $p\colon X^+\times T'\to X^+$ the projection. Let $X\subseteq X^+$ be closed, with interior $X^\circ$, let $O,O'\subseteq X^+$ be open, and let $r\colon O\to X\cap O'$ be a map with $r(z)=z$ for $z\in O\cap X$ and $d(r(z),z)\le w$ for $z\in O$. 
Let $f\colon W\to X^+\times T'$ be a homeomorphism over $O'\times T'$, and set $W_X=f^{-1}(X\times T')$ and $f_X=f|\colon W_X\to X\times T'$. Let $Y\subseteq X$ with $Y_\delta\subseteq X^\circ\cup O$. 
If $f$ is a $\delta$-equivalence over $Y$ with respect to $p$, then $f_X$ is a $(\delta+2w)$-equivalence over $Y$ with respect to $p|_{X\times T'}$.
\end{lemma}

\begin{proof}
Let $\bar r\colon X^\circ\cup O\to X$ be $r$ on $O$ and the identity on $X^\circ$. It is well defined and continuous, and $d(\bar r(z),z)\le w$.
Let $D=f^{-1}((X^\circ\cup O)\times T')$, and define $R\colon D\to W_X$ by $R(x)=x$ if $f(x)\in X^\circ\times T'$, and by $R(x)=f^{-1}((r\times\id)f(x))$ if $f(x)\in O\times T'$, where $f^{-1}$ is the inverse of the homeomorphism $f^{-1}(O'\times T')\to O'\times T'$. 
If $f(x)\in(X\cap O)\times T'$, then $(r\times\id)f(x)=f(x)$ lies in $O'\times T'$, so the second formula gives $R(x)=x$. Hence $R$ is well defined and continuous on the open cover of $D$ given by the two conditions, $R$ is the identity on $D\cap W_X$, and $fR=(\bar r\times\id)f$.

Let $(g,\Theta,\Xi)$ be data for $f$ over $Y$. If $y\in p^{-1}(Y)$, then $\Xi(\{y\}\times I)$ lies in $p^{-1}(Y_\delta)$, so $g(y)\in D$. 
Set $g_X=Rg$ and $\Xi_X=(\bar r\times\id)\Xi$; since $\bar r$ is the identity on $X\cap(X^\circ\cup O)$, $\Xi_X$ is a homotopy from $(\bar r\times\id)fg=f_Xg_X$ to the inclusion of $p^{-1}(Y)$. 
If $x\in W_X$ and $pf(x)\in Y$, then $f\Theta(\{x\}\times I)\subseteq p^{-1}(Y_\delta)$, so $\Theta(\{x\}\times I)\subseteq D$, and $\Theta_X=R\Theta$ is a homotopy from $g_Xf_X(x)$ to $R(x)=x$. 
The paths $p\Xi_X(\{y\}\times I)=\bar r(p\Xi(\{y\}\times I))$ and $pf_X\Theta_X(\{x\}\times I)=\bar r(pf\Theta(\{x\}\times I))$ have diameter less than $\delta+2w$.
\end{proof}

Finally, we need a lemma which localizes homotopies.

\begin{lemma}[Localization]\label{lem:cutoff}
Let $\varpi\colon V\to Z$ be a map to a metric space, let $f\colon W\to V$ be a map, let $V_2\subseteq V$ be open, and set $W_2=f^{-1}(V_2)$. 
Let  $H\colon W_2\times I\to V_2$ be a homotopy from $f|_{W_2}$ to a map $f'$, with $\varpi$-tracks of diameter less than $\epsilon$, and let $\mathcal M$ be the set of points of $W_2$ at which $H$ is not constant. 
Let $\beta\colon Z\to[0,1]$ be continuous with $\varpi^{-1}(\operatorname{supp}\beta)\subseteq V_2$, and let $C_0\subseteq Z$ with $\beta=1$ on $(C_0)_\epsilon$. 
Then
\[
 \bar H(x,s)=H\bigl(x,s\,\beta(\varpi f(x))\bigr)\ (x\in W_2),\qquad
 \bar H(x,s)=f(x)\ (x\notin W_2),
\]
is a homotopy from $f$ to a map $\bar f$, with $\varpi$-tracks of diameter less than $\epsilon$, which is constant at every point outside $\mathcal M$.
Moreover:
\begin{enumerate}
\item $\bar f^{-1}(\varpi^{-1}(C_0))=f'^{-1}(\varpi^{-1}(C_0))$, and $\bar f=f'$
on this set;
\item $\bar f^{-1}(v)=f^{-1}(v)$ for every $v\in V\setminus H(\mathcal M\times
I)$.
\end{enumerate}
\end{lemma}

\begin{proof}
The set $\varpi^{-1}(\operatorname{supp}\beta)$ is closed in $V$ and contained in $V_2$. So $W_2$ and $W\setminus f^{-1}(\varpi^{-1}(\operatorname{supp}\beta))$ form an open cover of $W$. 
The two formulas are continuous on these sets and agree on their intersection, where $\beta\varpi f=0$. Each track of $\bar H$ is contained in a track of $H$, and $\bar H$ is constant at points outside $\mathcal M$.

(1) Since $C_0\subseteq\operatorname{supp}\beta$, we have $\varpi^{-1}(C_0)\subseteq V_2$. Let $\bar f(x)\in\varpi^{-1}(C_0)$. 
If $x\notin W_2$, then $\bar f(x)=f(x)\notin V_2$, which is impossible. 
So $x\in W_2$, and $\varpi f(x)$ and $\varpi\bar f(x)$ lie on a track of $H$. Hence $\varpi f(x)\in (C_0)_\epsilon$, so $\beta(\varpi f(x))=1$ and $\bar f(x)=f'(x)$. Conversely, if $x\in W_2$ and $f'(x)\in\varpi^{-1}(C_0)$, then $\varpi f(x)\in(C_0)_\epsilon$, and again $\bar f(x)=f'(x)$.

(2) If $x\notin\mathcal M$, then $\bar f(x)=f(x)$. If $x\in\mathcal M$, then both $f(x)=H(x,0)$ and $\bar f(x)$ lie in $H(\mathcal M\times I)$. Hence, for $v\notin H(\mathcal M\times I)$, $\bar f(x)=v$ if and only if $f(x)=v$.
\end{proof}

We need a local consequence of the fibered controlled rigidity theorem of Farrell and Hsiang. The control data in Definition~\ref{def:over} have domains over a subset of the base. This is the local convention used, for ordinary control, in \cite[pp.~587--588]{ChapmanFerry}. We pass to compact manifolds before applying the fibered theorem.

\begin{theorem}[Local form of the Farrell--Hsiang theorem]\label{thm:FH}
Let $X$ be a PL manifold, possibly with boundary, with a compatible metric.
Let $p\colon X\times T'\to X$ be projection, where $T'$ is a torus of positive dimension and $m=\dim(X\times T')\ge6$. For every compact $C\subseteq X$ and $\epsilon>0$ there is $\delta>0$ with the following property. 
Let $f\colon W\to X\times T'$ be a proper map from a topological $m$-manifold such that
\[
 f^{-1}(\partial X\times T')=\partial W
\]
and $f$ is a homeomorphism over an open neighborhood of $\partial X\times T'$. If $f$ is a $\delta$-equivalence over $C_\epsilon$ with respect to $p$, then $f$ is homotopic rel $\partial W$, with $p$-tracks of diameter less than $\epsilon$, to a map which is a homeomorphism over $C\times T'$.
\end{theorem}

\begin{proof}
For the fiber hypothesis of \cite[(7.1)]{FH83}, take the closed aspherical manifold there to be $S^1$. With disk dimension zero its products with tori give every positive-dimensional torus fiber. 
The Whitehead groups $\Wh(\bz^{j+1})$ vanish by \eqref{eq:K}. Each $I^b$-bundle over $T^{j+1}$ is a compact aspherical manifold with fundamental group $\bz^{j+1}$.
In dimensions at least six its structure set rel boundary vanishes by the free abelian case of Borel uniqueness \cite[Theorem~D(1)]{DavisHillman2025} (see also \cite{BartelsLueck2012}). 
Thus Theorem~A and its Addendum in \cite[pp.~670--671]{FH83} apply to the trivial torus bundle.
Their hypothesis (7.4) requires the inverse homotopy identities over the indicated subset of the base. We construct a globally defined proper comparison map and proper homotopies realizing those identities there.

We may assume $C\ne\varnothing$. Choose a compact codimension-zero PL neighborhood $P$ of $C$ contained in $C_\epsilon$ such that its relative frontier $L$ in $X$ is bicollared, with the collar respecting $\partial X$.
For example, triangulate $(X,\partial X)$ finely near $C$ and choose a compactly supported PL function equal to one near $C$ with support in $C_\epsilon$. 
Take its superlevel set at a value in $(0,1)$ different from the vertex values. Linear slicing between adjacent vertex levels gives the collar, also on the boundary subcomplex. 
By removing successively wider open bands of the inner collar choose compact $P_0,P_1$ with
\[
 C\subset\interior_X P_0,\qquad P_0\subset\interior_X P_1,\qquad
 P_1\subset\interior_X P.
\]
Collapsing the remaining collar band gives a retraction $r\colon P\to P_0$. On any component with empty relative frontier use the identity.

Double $P$ along $L$ to obtain a compact manifold $D=P_+\cup_L P_-$.
Its boundary is obtained by doubling $P\cap\partial X$ along $L\cap\partial X$.  Write $\ell\colon D\to P$ for the fold and view $C$ in $P_+$. 
Choose a compatible metric on $D$ for which the fold is $1$-Lipschitz, by adding $d_X(\ell u,\ell v)$ to any compatible metric.
Write $U_a=\{v\in D:d_D(v,C)<a\}$. Choose $0<\eta<\epsilon/4$ sufficiently small for Theorem~A on $D$ and so that $\cl U_{5\eta}$ lies in the relative interior of the first copy of $P_0$. Let $\delta_D$ be the number supplied there for $C$ and $\eta$. Choose $\delta>0$ so that the $\delta$-neighborhood of $P_0$ in $X$ lies in $\interior_X P_1$ and any two points of $P_1$ at $X$-distance less than $\delta$ have $D$-distance less than $\delta_D$ in the first copy. 
This is possible by compactness and uniform continuity. All choices thus far are independent of $f$.

We next cut the source to produce a compact manifold mapping to $P\times T'$.
For this construction only, perturb $f$ to a map $f_*$ transverse to $L\times T'$ with respect to its collar. 
Use relative topological microbundle transversality \cite[Essay III, Theorem~1.1]{KirbySiebenmann}.
The normal bundle has rank one, and both $m$ and $m-1$ exceed four. The given homeomorphism near $\partial X\times T'$ pulls the collar back there. 
Thus $f$ is already transverse near $\partial W$, which we include in the fixed set of the relative theorem. This also handles $m=6$, when a separate perturbation on $\partial W$ would have four-dimensional inverse image. 
Choose a compact collar neighborhood of $L\times T'$ disjoint from $P_1\times T'$. The part of $f^{-1}(L\times T')$ outside the open set of boundary transversality is compact, by properness, and maps into the target interior. 
Support the perturbation in a relatively compact neighborhood of this part inside
the inverse image of the collar interior and the target interior. Choose it small enough that changed images stay in both interiors.
Then $f_*$ is proper, has the same boundary behavior as $f$, and agrees with $f$ over $P_1\times T'$ with the same preimage. If $L$ is empty, put $f_*=f$.

Now $W_P=f_*^{-1}(P\times T')$ is a compact manifold with two boundary pieces, the part in $\partial W$ and the inverse image of $L\times T'$. The latter has a product neighborhood on both sides by transversality, also where it meets $\partial W$ by the relative choice. 
Double $W_P$ along that piece to form $\widehat W$. Doubling $f_*|_{W_P}$ yields a map
$\widehat f\colon\widehat W\to D\times T'$ taking precisely $\partial\widehat W$ homeomorphically onto $\partial D\times T'$.
Over the interior of $P_1$ in the first copy the entire preimage identifies with the original preimage, and $\widehat f$ there identifies with $f$.

Let $(g,\Theta,\Xi)$ be the given data over $C_\epsilon$. Define 
\[
 \widehat g(v,t)=g(r\ell(v),t)\quad\text{in the first copy of }W_P.
\]
Indeed $pfg(r\ell(v),t)$ is within $\delta$ of $r\ell(v)\in P_0$ by $\Xi$, hence belongs to $\interior_X P_1$. 
Both $\widehat f$ and $\widehat g$ are proper because their domains are compact. Over $\cl U_{3\eta}$, the fold and retraction are the identity in the first copy. 
The original $\Theta$ and $\Xi$ therefore give inverse homotopies there for $\widehat f$ and $\widehat g$. 
Every projected point of such a track is within $\delta$ of its identity endpoint in the base, hence in $\interior_X P_1$. Consequently the tracks lift to the indicated first copies and have $D$-diameter less than $\delta_D$ by the choice of $\delta$.

For precision, choose $\chi\colon D\to[0,1]$ equal to one on $\cl U_{2\eta}$ and supported in $U_{3\eta}$. Advance each of these homotopies at time $s$ only to time $s\chi(v)$, using for $v$ the base coordinate of the argument on the target and the base coordinate of $\widehat f(w)$ on the source. 
Outside $U_{3\eta}$ use the constant homotopy at the corresponding composition. This gives proper homotopies on the whole compact domains. Over $U_{2\eta}$ their endpoints
are the identity inclusions and their base tracks have diameter less than $\delta_D$. 
These are the inverse identities required over $C_{2\eta}$ by the qualification following (7.4) in \cite{FH83}. The restrictions over $\cl U_{2\eta}$ also have compact domains.

Apply Theorem~A on $D$ with tolerance $\eta$, and its Addendum on $\partial D$. Write $\widehat H$ for the resulting homotopy. It fixes $\partial\widehat W$ and its base tracks have diameter less than $\eta$.
The homeomorphism conclusion on the $\eta$-neighborhood yields a homeomorphism over $C\times T'$: every track ending over $C$ starts over $U_\eta$, so no additional preimages of $C\times T'$ can enter from outside this neighborhood.
Transfer the homotopy to $W$ as follows. Above $U_{4\eta}$ in the first copy, use $\widehat H(w,s\chi(pf(w)))$, and elsewhere use the constant homotopy at $f(w)$. When the cutoff is positive, the whole track lies over $U_{4\eta}$, so this formula takes values in the original target. 
The support condition gives continuity across the overlap. The fold bounds the original base-track diameters by $\eta<\epsilon$, and the homotopy fixes $\partial W$. For either the transferred or the doubled homotopy, a track ending over $C$ must have started over $U_\eta$ in the first copy: for the transferred homotopy this holds also for stationary tracks.
On these points $\chi=1$. Thus the endpoint has exactly the same restriction and inverse over $C\times T'$ as the doubled endpoint.
\end{proof}

\begin{remark}\label{rem:FH}
The Addendum to \cite[Appendix, Theorem~A]{FH83} is applied to the whole boundary of the doubled base. In Lemma~\ref{lem:slab}, Claim~2 supplies the open neighborhood of the cutting boundary on which the incoming map is already a homeomorphism. The fibered theorem used on the double is proved in~\cite{MR711990}.
\end{remark}

\subsection{Torus bundle charts and face regions}\label{sec:charts} \label{sec:regions}

In this subsection we compare control over $\pi^{-1}(\partial F)$ with control over the bases of trivial torus bundles. Fix $k$ with $3\le k\le n$ and a $k$-face $F$ of $P$. Set $T=T^n/\Lambda(F)\cong T^k$, $E_F=T\times\partial F$ and $B_F=\pi^{-1}(\partial F)$, and let $q_F\colon E_F\to B_F$, $(\bar t,u)\mapsto[t,u]$, be the restriction of $q_k$ (Proposition~\ref{prop:targetcyl}). Recall that $q_F(\bar t,u)=q_F(\bar t',u')$ if and only if $u=u'$ and $\bar t^{-1}\bar t'\in T_{G(u)}$, where $G(u)$ is the face of $F$ containing $u$ in its relative interior and $T_G=\Lambda(G)/\Lambda(F)\subseteq T$ for a face $G$ of $F$.

The face $F$ is a simple polytope. Let $H_1,\dots,H_m$ be its facets, and let $\ell_i$ be the affine function on the affine span $\operatorname{aff}F$ with $F\subseteq\{\ell_i\ge0\}$, $H_i=F\cap\{\ell_i=0\}$ and $|\nabla\ell_i|=1$. For a proper face $G$ of $F$ set $I(G)=\{i:G\subseteq H_i\}$. Then $|I(G)|=k-\dim G$ and $G=F\cap\bigcap_{i\in I(G)}H_i$. Define, on $F$,
\[
 a_G=\max_{i\in I(G)}\ell_i,\qquad b_G=\min_{i\notin I(G)}\ell_i,
\]
and let $\operatorname{St}_G=\{u\in\partial F:b_G(u)>0\}$. A point $u$ of $\partial F$ lies in $\operatorname{St}_G$ if and only if $G(u)\supseteq G$.
The torus $T_G$ has dimension $k-\dim G\geq1$, and $T_{G'}\subseteq T_G$ if $G\subseteq G'$. The functions $a_G$ and $b_G$ are $1$-Lipschitz.

We give $T$ a flat metric, $\partial F$ the Euclidean metric of $\operatorname{aff}F$, $T/T_G$ the quotient metric and $(T/T_G)\times\partial F$ the sum metric; $B_F$ carries the metric of $M$.
Define
\[
 p_G\colon E_F=T\times\partial F\longrightarrow(T/T_G)\times\partial F,
 \qquad (t,u)\longmapsto(tT_G,u).
\]
After a choice of splitting $T\cong(T/T_G)\times T_G$, which exists because the lattice sequence splits, $p_G$ is the projection of a trivial bundle whose fiber is the torus $T_G$.

The following lemma compares the two kinds of control.

\begin{lemma}[Comparison of controls]\label{lem:compare}
There is a nondecreasing function $\omega$ on $[0,\infty)$, with $\omega(x)\to0$ as $x\to0$ and depending only on $F$ and the metrics, such that the following hold for every proper face $G$ of $F$.
\begin{enumerate}
\item If $y=(t,u)$ and $y'=(t',u')$ lie in $E_F$, $d(p_Gy,p_Gy')\le\epsilon$ and $a_G(u)\le\rho$, then $d_B(q_Fy,q_Fy')\le\omega(\epsilon+\rho)$.
\item If $G\subseteq G'$, then $d(p_Gy,p_Gy')\le d(p_{G'}y,p_{G'}y')$ for all $y,y'\in E_F$.
\item For every compact $K\subseteq\operatorname{St}_G$ and every $\epsilon>0$ there is $\theta>0$ such that $d(p_Gy,p_Gy')<\epsilon$ whenever $y,y'\in T\times K$ and $d_B(q_Fy,q_Fy')<\theta$.
\end{enumerate}
\end{lemma}

\begin{proof}
By Hoffman's error bound for systems of linear inequalities~\cite{Hoffman}, there is $\gamma_0\geq1$ such that $\operatorname{dist}(u,G)\leq\gamma_0\, a_G(u)$ for every proper face $G$ and every $u\in F$. Let $\omega_q$ be a nondecreasing modulus of uniform continuity of $q_F$ on the compact space $E_F$, for the sum metric on $T\times\partial F$, and set $\omega(x)=2\omega_q(\gamma_0x)+\omega_q(2x)$.

(1) Choose $g\in G$ with $|u-g|\leq\gamma_0\rho$, and write $t'=tsr$ with $s\in T_G$ and $d(r,1)=d(tT_G,t'T_G)\leq\epsilon$. If $g\in G$, then $G(g)\subseteq G$, so $T_G\subseteq T_{G(g)}$ and $[ts,g]=[t,g]$. Hence \begin{align*}
 d_B([t,u],[t',u'])&\leq d_B([t,u],[t,g])+d_B([ts,g],[ts,u])+d_B([ts,u],[tsr,u'])\\
 &\leq 2\omega_q(\gamma_0\rho)+\omega_q(2\epsilon),
\end{align*}
because $|u-u'|\leq\epsilon$ and the flat metric is translation invariant.

(2) Since $T_{G'}\subseteq T_G$, the projection $T/T_{G'}\to T/T_G$ does not increase distances.

(3) If $u\in K$, then $T_{G(u)}\subseteq T_G$, so $q_F(t,u)$ determines $u$ and $tT_G$. Hence $\pi_G([t,u])=(tT_G,u)$ is a well-defined map on $Q_K=q_F(T\times K)$ with $p_G=\pi_G\circ q_F$ on $T\times K$. 
It is continuous, because $q_F|_{T\times K}$ is a closed map from a compact space onto $Q_K$, and it is uniformly continuous because $Q_K$ is compact.
\end{proof}

We also need the following maps, which push points towards a face.

\begin{lemma}[Pushing in]\label{lem:push}
There is $L\ge1$, depending only on $F$, with the following property. Let $G$ be a proper face of $F$, and let $\rho,w>0$. There is a map $r_G\colon\{u\in\partial F:a_G(u)<\rho+w,\ b_G(u)>Lw\}\to\partial F$ such that $r_G(u)=u$ if $a_G(u)\le\rho$, and such that $a_G(r_G(u))=\min(a_G(u),\rho)$, $|r_G(u)-u|\le L\,(a_G(u)-\rho)^+$ and $b_G(r_G(u))\ge b_G(u)-L\,(a_G(u)-\rho)^+$ for all $u$.
\end{lemma}

\begin{proof}
Let $d=k-\dim G$, and let $\kappa$ be an affine retraction of $\operatorname{aff}F$ onto $\operatorname{aff}G$. Since the linear parts of the $\ell_i$, $i\in I(G)$, are linearly independent with common kernel the direction space of $G$, the map $\Psi_G(u)=(\kappa(u),x(u))$, $x(u)=(\ell_i(u))_{i\in I(G)}$, is an affine isomorphism $\operatorname{aff}F\to\operatorname{aff}G\times\br^d$. 
Let $L_G$ be $\sqrt d$ times the norm of the linear part of $\Psi_G^{-1}$, and let $L\ge1$ be at least the maximum of the $L_G$. For $u$ in the given domain set $\lambda(u)=\min(1,\rho/a_G(u))$, with $\lambda(u)=1$ if $a_G(u)=0$, and
$r_G(u)=\Psi_G^{-1}(\kappa(u),\lambda(u)x(u))$. Then $|r_G(u)-u|\le L_G(1-\lambda(u))a_G(u)=L_G(a_G(u)-\rho)^+$. 
Since the $\ell_i$ are $1$-Lipschitz, $\ell_i(r_G(u))\geq b_G(u)-L(a_G(u)-\rho)^+>0$ for $i\notin I(G)$, while $\ell_i(r_G(u))=\lambda(u)\ell_i(u)\ge0$ for $i\in I(G)$, with equality for some $i$: as $b_G(u)>0$, the facets containing $u\in\partial F$ belong to $I(G)$. Hence $r_G(u)\in\partial F$, and the remaining assertions follow.
\end{proof}

We now define the regions around the faces of $F$. Since $F$ is simple, $k+1$ distinct facets of $F$ have empty intersection, and a set $S$ of facets with nonempty intersection meets in a face of codimension $|S|$, whose set $I(\cdot)$ is exactly $S$. 
By compactness there is $c_1>0$ such that $\max_{i\in S}\ell_i\geq c_1$ on $F$ for every set $S$ of facets with empty intersection. A \emph{scale} is a number $\sigma_0$ with $0<\sigma_0<c_1/4$. Given a scale, set 
\[
 \sigma_j=16^{-j}\sigma_0,\qquad \rho_j=\sigma_j/2\quad(0\le j\le k-1),
 \qquad \tau=\sigma_{k-1}/100.
\]
For a proper face $G$ of $F$, of dimension $j$, define subsets of $\partial F$ by
\[
\begin{aligned}
 \operatorname{St}''_G&=\{b_G>\sigma_j-2\tau\},&
 \operatorname{Good}(G)&=\{a_G\leq\rho_j,\ b_G\geq\sigma_j\},\\
 \operatorname{Touch}(G)&=\{a_G\leq\rho_j,\ b_G>\sigma_j-2\tau\},&
 \operatorname{Deep}(G)&=\{a_G\leq\rho_j/2,\ b_G\geq2\sigma_j\},
\end{aligned}
\]
\[
 \operatorname{Front}(G)=\{|a_G-\rho_j|\leq\tau,\ b_G>\sigma_j-2\tau\}.
\]
Note that $\sigma_j-2\tau>\sigma_j/2=\rho_j$ and $\operatorname{Deep}(G)\subseteq\operatorname{Good}(G)\subseteq \operatorname{Touch}(G)$.

\begin{lemma}[Regions]\label{lem:regions}
Fix a scale, and let $G$ be a proper face of $F$, with $j=\dim G$.
\begin{enumerate}
\item $\operatorname{St}''_G$ is open in $\partial F$, and its closure lies in $\operatorname{St}_G$. The set $\operatorname{Touch}(G)$ is closed in $\operatorname{St}''_G$, and it is a PL manifold whose boundary is its frontier $\operatorname{Touch}(G)\cap\{a_G=\rho_j\}$ in $\operatorname{St}''_G$. If $G$ is a facet, then $\operatorname{Touch}(G)=\operatorname{St}''_G$ and $\operatorname{Front}(G)=\varnothing$.
\item Let $u\in\partial F$ with $b_G(u)>\sigma_j-2\tau$, and let $G'$ be a proper face with $\dim G'\ge j$ and $u\in\operatorname{Touch}(G')$. Then $G\subseteq G'$. In particular, if $G'\ne G$ and $\dim G'=j$, then $\operatorname{Touch}(G')$ is disjoint from $\operatorname{Touch}(G)$ and from $\operatorname{Front}(G)$.
\item Every point of $\partial F$ lies in $\operatorname{Deep}(G'')$ for some proper face $G''$.
\item Let $u\in\operatorname{Front}(G)$. There is a face $G^*\supsetneq G$ with $u\in\operatorname{Deep}(G^*)$, and $u\notin\operatorname{Touch}(G')\setminus\operatorname{Good}(G')$ for every face $G'$ with $j<\dim G'<\dim G^*$.
\item If $u\in\partial F$ and $G$ is a face of minimal dimension with $u\in\operatorname{Touch}(G)$, then $u\in\operatorname{Good}(G)$.
\end{enumerate}
\end{lemma}

\begin{proof}
(1) The set $\operatorname{St}''_G$ is open since $b_G$ is continuous, and its closure lies in $\{b_G\ge\sigma_j-2\tau\}\subseteq\operatorname{St}_G$.
Let $\Psi_G$ and $d=k-j$ be as in the proof of Lemma~\ref{lem:push}. A point of $\operatorname{St}_G$ lies on no facet outside $I(G)$, and neither do nearby points of $F$. 
Hence $\Psi_G$ restricts to an open embedding of $\operatorname{St}_G$ into $\operatorname{aff}G\times\partial\br^d_{\ge0}$, where $\partial\br^d_{\ge0}=\{x\in[0,\infty)^d:\min_ix_i=0\}$, and $a_G$ corresponds to $\max_ix_i$. Thus $\operatorname{Touch}(G)$ corresponds to the intersection of the open set $\Psi_G(\operatorname{St}''_G)$ with $\operatorname{aff}G\times L_{\rho_j}$, where $L_\rho=\{x\in\partial\br^d_{\ge0}:\max_ix_i\le\rho\}$. 
The frontier of $L_\rho$ in $\partial\br^d_{\ge0}$ is $\{\max_ix_i=\rho\}$: a point $x$ with $\max_ix_i=\rho$ is the limit of the points $(1+1/m)x\notin L_\rho$.
Projection along $(1,\dots,1)$ maps $L_\rho$ bijectively, hence homeomorphically, onto the projection of the cube $[0,\rho]^d$, a convex polytope of dimension $d-1$: the line through $x\in[0,\rho]^d$ in direction $(1,\dots,1)$ meets $L_\rho$ exactly once. The inverse on the quotient hyperplane sends a representative $y$ with $\sum_i y_i=0$ to $y-(\min_i y_i)(1,\dots,1)$, so this homeomorphism is PL. 
It carries $\{x\in L_\rho:\max_ix_i=\rho\}$ onto the boundary of that polytope, because the line through $x\in L_\rho$ meets the open cube if and only if $\max_ix_i<\rho$. 
This proves the assertions about $\operatorname{Touch}(G)$. If $G$ is a facet, then $d=1$, so $a_G=0$ on $\operatorname{St}_G$. Hence $\operatorname{Touch}(G)=\operatorname{St}''_G$, and $\operatorname{Front}(G)=\varnothing$ because $\rho_j>\tau$.

(2) Let $i\in I(G')\setminus I(G)$. Then $\ell_i(u)\leq a_{G'}(u)\leq\rho_{\dim G'}\leq\rho_j$, whereas $\ell_i(u)\geq b_G(u)>\sigma_j-2\tau>\rho_j$, a contradiction. Hence $I(G')\subseteq I(G)$, that is, $G\subseteq G'$. 
The second sentence follows, since $b_G>\sigma_j-2\tau$ on $\operatorname{Touch}(G)$ and on $\operatorname{Front}(G)$.

(3) Let $u\in\partial F$, and let $y_1\leq y_2\leq\cdots$ be the values $\ell_i(u)$ in increasing order. Then $y_1=0$, and $y_{k+1}\geq c_1>2\sigma_0$ because $k+1$ facets have empty intersection. Let $s\in\{1,\dots,k\}$ be minimal with $y_{s+1}\geq2\sigma_{k-s}$. If $s\geq2$, minimality gives $y_s<2\sigma_{k-s+1}$. In all cases $y_s<c_1$, so the $s$ facets with the smallest values meet in a face $G''$ of dimension $j''=k-s$, and $b_{G''}(u)=y_{s+1}\geq2\sigma_{j''}$. 
Moreover $a_{G''}(u)=y_s\le\rho_{j''}/2$: for $s=1$ because $y_1=0$, and for $s\ge2$ because $2\sigma_{j''+1}=\rho_{j''}/4$.

(4) Let $d=k-j$, and let $x_{(1)}\geq\cdots\geq x_{(d)}$ be the values $\ell_i(u)$, $i\in I(G)$, in decreasing order. Since $b_G(u)>0$, the facets containing $u$ belong to $I(G)$, so $x_{(d)}=0<\rho_j-\tau\le a_G(u)=x_{(1)}$.
In particular $d\ge2$, that is, $j\le k-2$, and $x_{(1)}\geq\rho_j-\tau\geq4\sigma_{j+1}$. Let $m\in\{1,\dots,d-1\}$ be minimal with $x_{(m+1)}\leq\rho_{j+m}/2$, and let $G^*$ be the intersection of the facets in $I(G)$ other than those carrying $x_{(1)},\dots,x_{(m)}$. 
It is a face of dimension $j+m$ containing $G$, with $a_{G^*}(u)=x_{(m+1)}\leq\rho_{j+m}/2$ and $b_{G^*}(u)=\min(b_G(u),x_{(1)},\dots,x_{(m)})$. 
Here $b_G(u)>\sigma_j-2\tau\geq2\sigma_{j+m}$, and for $2\leq r\leq m$ minimality gives $x_{(r)}>\rho_{j+r-1}/2=4\sigma_{j+r}$. Hence $b_{G^*}(u)\geq2\sigma_{j+m}$ and $u\in\operatorname{Deep}(G^*)$.

Now let $j<j'=\dim G'<j+m$, and suppose $u\in\operatorname{Touch}(G')$ but $b_{G'}(u)<\sigma_{j'}$. By (2), $I(G')\subseteq I(G)$, and $I(G)\setminus I(G')$ has $m'=j'-j<m$ elements. 
Since $b_G(u)>\sigma_{j'}$, some $i\in I(G)\setminus I(G')$ has $\ell_i(u)<\sigma_{j'}$. By the estimates above, $x_{(r)}\geq4\sigma_{j'}$ for $r\leq m'$. So the indices carrying $x_{(1)},\dots,x_{(m')}$ are not all in $I(G)\setminus I(G')$, and one of them, $i'$, lies in $I(G')$. Then $4\sigma_{j'}\leq\ell_{i'}(u)\leq a_{G'}(u)\leq\rho_{j'}=\sigma_{j'}/2$, a contradiction.

(5) Suppose $b_G(u)<\sigma_j$. Set $G_0=G$. Inductively, for $r\geq1$ suppose $G_{r-1}$ is a face of dimension $j-r+1$ with $a_{G_{r-1}}(u)<\sigma_{j-r+1}$ and $b_{G_{r-1}}(u)<\sigma_{j-r+1}$. 
Choose $i_r\notin I(G_{r-1})$ with $\ell_{i_r}(u)<\sigma_{j-r+1}$. The facets $I(G_{r-1})\cup\{i_r\}$ satisfy $\ell_i(u)<\sigma_{j-r+1}<c_1$. If $r=j+1$, these are $k+1$ facets, which is impossible. Otherwise they meet in a face $G_r$ of dimension $j-r$ with $a_{G_r}(u)<\sigma_{j-r+1}=\rho_{j-r}/8$. By minimality of $\dim G$, $u\notin\operatorname{Touch}(G_r)$, so $b_{G_r}(u)\leq\sigma_{j-r}-2\tau<\sigma_{j-r}$, and the induction continues. 
It must stop at $r=j+1$ with a contradiction.
\end{proof}

\subsection{Straightening slabs and cylinders}\label{sec:slabs}

We keep the notation of Section~\ref{sec:charts}, and write points of $E_F\times\br$ as $(t,u,h)$ with $t\in T$, $u\in\partial F$ and $h\in\br$. Let $Q=q_F\times\id\colon E_F\times\br\to B_F\times\br$, where $B_F\times\br$ carries the sum metric. For a proper face $G$ of $F$ let $Z_G=(T/T_G)\times\partial F\times\br$, with the sum metric, and $c_G=p_G\times\id\colon E_F\times\br\to Z_G$. Let $\pi_0\colon E_F\times\br\to\partial F\times\br$ be the projection. Let $\omega_\pi(x)=\sup\{|u-u'|:d_B(q_F(t,u),q_F(t',u'))\le x\}$. This is a nondecreasing function, and $\omega_\pi(x)\to0$ as $x\to0$, because $u=\pi(q_F(t,u))$ and the orbit map $\pi$ is uniformly continuous on $B_F$.

The following lemma is the main step in the proof of Proposition~\ref{prop:straighten}.

\begin{lemma}[Slabs]\label{lem:slab}
Let $F$ be a $k$-face of $P$, $3\le k\le n$. Let $h_-<h_+$ and $\nu>0$ with $h_+-h_->2\nu$, set $J=[h_-,h_+]$ and $\nu'=\nu/(2k+2)$, and let $J^+$ be an open interval containing $[h_--\nu,h_++\nu]$. 
For every $\epsilon>0$ there is $\delta>0$ with the following property. Let $W$ be a $2k$-manifold without boundary and $\phi\colon W\to E_F\times J^+$ a proper map which is a $\delta$-equivalence over $B_F\times J$ with respect to $Q$.
\begin{enumerate}
\item[(a)] Then $\phi$ is homotopic to a map which is a homeomorphism over $E_F\times[h_-+\nu,h_+-\nu]$.
\item[(b)] If $\phi$ is a homeomorphism over $E_F\times\bigl((h_--\nu,h_-+\nu)\cup(h_+-\nu,h_++\nu)\bigr)$, then $\phi$ is homotopic to a map which is a homeomorphism over $E_F\times(h_--\nu,h_++\nu)$.
\end{enumerate}
In both cases the homotopy can be chosen with $Q$-tracks of diameter less than $\epsilon$, constant outside $\phi^{-1}(E_F\times[h_-+\nu',h_+-\nu'])$, and such that its nonconstant tracks lie in $E_F\times[h_-+\nu',h_+-\nu']$.
\end{lemma}

\begin{proof}
We treat both cases together. Let $G_1,\dots,G_{\bar s}$ be the proper faces of $F$, numbered so that $j_s=\dim G_s$ is nonincreasing in $s$; the index $s$ is called a \emph{stage}. For $0\le i\le k$ set
\[
 J_i=[h_-+\lambda_i,\,h_+-\lambda_i],\qquad
 \lambda_i=\frac{(k+1-i)\nu}{k+1},\qquad \mu_i=\frac{(i+1)\nu}{k+1}.
\]
For each stage $s$ define intervals $D_s\subseteq A_s\subseteq A^+_s$ as follows. In case (a), $A_s=A_s^+=\interior J_{j_s+1}$ and $D_s=J_{j_s}$. In case (b), $A_s=D_s=[h_-+\mu_{j_s},h_+-\mu_{j_s}]$ and $A_s^+=J^+$. 
In both cases $A_s\subseteq[h_-+2\nu',h_+-2\nu']$, and in case (a) the distance from $D_s$ to $\br\setminus A_s$ is $2\nu'$. If $s'<s$, then $j_{s'}\ge j_s$, so $A_{s'}\supseteq A_s$ in case (a), and $A_{s'}\subseteq A_s$ in case (b).

Fix a scale $\sigma_0$, to be chosen below, and the corresponding regions of Section~\ref{sec:regions}. 
For a stage $s$ set $c_s=c_{G_s}$, $Z_s=Z_{G_s}$, $R_s=\{a_{G_s}\le\rho_{j_s},\ b_{G_s}\ge\sigma_{j_s}-\tau\}$, 
\[
 \operatorname{Act}_s=\operatorname{Touch}(G_s)\times A_s,\qquad
 \operatorname{Rep}_s=R_s\times D_s\qquad(\subseteq\partial F\times\br),
\]
\[
 X_s^+=(T/T_{G_s})\times\operatorname{St}''_{G_s}\times A_s^+,\qquad
 X_s=(T/T_{G_s})\times\operatorname{Act}_s,\qquad
 C_s=(T/T_{G_s})\times\operatorname{Rep}_s,
\]
and $V_s=c_s^{-1}(X_s)=T\times\operatorname{Act}_s$. After a choice of splitting $T\cong(T/T_{G_s})\times T_{G_s}$, $c_s^{-1}(X_s^+)=X_s^+\times T_{G_s}$ is an open subset of $E_F\times J^+$, and $c_s$ is the projection. 
By Lemma~\ref{lem:regions}(1) and the product PL structures on the torus and the interval, $X_s$ is a PL manifold, closed in $X_s^+$, whose boundary $\partial X_s$ is its frontier in $X_s^+$; in case (b) the boundary contains $(T/T_{G_s})\times\operatorname{Touch}(G_s)\times\partial A_s$.
Moreover $\dim(X_s\times T_{G_s})=2k\ge6$, and $C_s$ is a compact subset of $X_s$, since $R_s$ is closed in $\partial F$ and contained in $\operatorname{Touch}(G_s)$.

\emph{Constants.} Let $\omega$ and $L$ be as in Lemmas~\ref{lem:compare} and~\ref{lem:push}. Choose the scale $\sigma_0$ with $\bar s(\omega(2\sigma_0)+\sigma_0)<\epsilon$. 
Then choose numbers $\epsilon_{\bar s}\ge\delta_{\bar s}\ge\epsilon_{\bar s-1}\ge \delta_{\bar s-1}\ge\dots\ge\epsilon_1\ge\delta_1>0$ as follows: $\epsilon_{\bar s}=\min\{\sigma_0,\tau/10,\nu'/10\}$; $\delta_s\le\epsilon_s$ is a number given by Theorem~\ref{thm:FH} for $X_s$, $C_s$ and $\epsilon_s$; and $\epsilon_{s-1}=\delta_s/(100\bar s(L+2))$. Set $\kappa_s=\delta_s/(100(L+2))$. Then $\sum_{s'<s}\epsilon_{s'}<\bar s\,\epsilon_{s-1}=\kappa_s$ for $s\ge2$, and the sum is $0$ for $s=1$. 
The set $K_s=\{a_{G_s}\le\rho_{j_s}+\tau,b_{G_s}\ge\sigma_{j_s}-3\tau/2\}$ is a compact subset of $\operatorname{St}_{G_s}$; let $\theta_s$ be given by Lemma~\ref{lem:compare}(3) for $K_s$ and $\kappa_s$. Finally let $\delta>0$ with $\delta\le\min_s\min\{\theta_s,\kappa_s\}$ and $\omega_\pi(\delta)<\tau/4$.

\emph{The induction.} Set $\phi_0=\phi$. For $s=1,\dots,\bar s$ we construct a homotopy $\Phi_s$ from $\phi_{s-1}$ to a map $\phi_s$ with the following properties.
\begin{enumerate}
\item[(I1)] $\Phi_s$ is constant at every point outside $\phi_{s-1}^{-1}(V_s)$, and each nonconstant track of $\Phi_s$ lies in $V_s$ and has $c_s$-diameter less than $\epsilon_s$.
\item[(I2)] $\phi_s$ is bijective over $T\times\operatorname{Rep}_s$.
\item[(I3)] $\phi_s^{-1}(v)=\phi_{s-1}^{-1}(v)$ for every $v\in(E_F\times J^+)\setminus V_s$.
\end{enumerate}
By (I1), if $\Phi_s$ moves $x$, then $\phi_{s-1}(x)$ lies over $A_s$, and the $h$-coordinate of $\phi(x)$ lies within $\sum_{s'<s}\epsilon_{s'}<\nu'$ of $A_s$. So all the homotopies $\Phi_s$ are constant outside the compact set $\phi^{-1}(E_F\times[h_-+\nu',h_+-\nu'])$, and all the maps $\phi_s$ are proper.

\emph{Claim 1.} Suppose that $\Phi_1,\dots,\Phi_{s-1}$ have been constructed, and let $z\in\partial F\times J^+$. Then $\phi_{s-1}$ is bijective over $T\times\{z\}$ in each of the following cases: 
(i) $z\notin\operatorname{Act}_{s'}$ for all $s'<s$, and $\phi$ is bijective over $T\times\{z\}$;
(ii) $z\in\operatorname{Rep}_{s''}$, where $s''$ is the largest index $s''<s$ with $z\in\operatorname{Act}_{s''}$.
This follows from (I2) and (I3), because $T\times\{z\}$ is disjoint from $V_{s'}$ if $z\notin\operatorname{Act}_{s'}$.

\emph{Claim 2.} Suppose that $\Phi_1,\dots,\Phi_{s-1}$ have been constructed. With $G=G_s$ and $j=j_s$, let $\Omega_s\subseteq\partial F\times J^+$ be the open set
\[
 \{|a_G-\rho_j|<\tau,\ b_G>\sigma_j-2\tau\}\times A_s
\]
in case (a), and
\[
 \{|a_G-\rho_j|<\tau,\ b_G>\sigma_j-2\tau\}\times(A_s)_{\nu'}\ \cup\
 \{a_G<\rho_j+\tau,\ b_G>\sigma_j-2\tau\}\times(\partial A_s)_{\nu'}
\]
in case (b), where $(\cdot)_{\nu'}$ is the open $\nu'$-neighborhood in $\br$. Then $\phi_{s-1}$ is a homeomorphism over $T\times\Omega_s$.

Since $\phi_{s-1}$ is proper and $T\times\Omega_s$ is open, it suffices to prove that $\phi_{s-1}$ is bijective over $T\times\{z\}$ for every $z=(u,h)\in\Omega_s$. First let $|a_G(u)-\rho_j|<\tau$ and $b_G(u)>\sigma_j-2\tau$. 
Then $u\in\operatorname{Front}(G)$, so $G$ is not a facet, and Lemma~\ref{lem:regions}(4) gives a face $G^*=G_{s^*}\supsetneq G$ with $u\in\operatorname{Deep}(G^*)$ such that $u\notin\operatorname{Touch}(G')\setminus\operatorname{Good}(G')$ when $j<\dim G'<\dim G^*$. Since $\dim G^*>j$, we have $s^*<s$. 
Suppose that $z\in\operatorname{Act}_{s'}$ for some $s'<s$, let $s''$ be the largest such index, and set $G''=G_{s''}$. Then $s''\ge s^*$. 
Indeed, in case (a) $A_{s^*}\supseteq A_s\ni h$, so $z\in\operatorname{Act}_{s^*}$; in case (b), if $s''<s^*$, then $A_{s''}\subseteq A_{s^*}$, so again $z\in\operatorname{Act}_{s^*}$, contradicting the choice of $s''$. 
Hence $\dim G''\le\dim G^*$. If $\dim G''=\dim G^*$, then $G''=G^*$ by Lemma~\ref{lem:regions}(2), since $u\in\operatorname{Touch}(G'')\cap \operatorname{Touch}(G^*)$; and $z\in\operatorname{Rep}_{s^*}$, because $u\in\operatorname{Deep}(G^*)\subseteq R_{s^*}$ and $h\in D_{s^*}$: in case
(a), $h\in A_s\subseteq J_{j+1}\subseteq J_{\dim G^*}=D_{s^*}$, and in case
(b), $h\in A_{s''}=D_{s^*}$. If $j<\dim G''<\dim G^*$, then $u\in\operatorname{Good}(G'')\subseteq R_{s''}$ and, as before, $h\in D_{s''}$, so $z\in\operatorname{Rep}_{s''}$. Finally, $\dim G''=j$ is impossible by Lemma~\ref{lem:regions}(2), since $G''\ne G$ and $b_G(u)>\sigma_j-2\tau$. So Claim 1(ii) applies. 
If $z\notin\operatorname{Act}_{s'}$ for all $s'<s$, then we are in case (b) and $h\notin A_{s^*}$. Since also $h\in(A_s)_{\nu'}$ and $\mu_{\dim G^*}\le\mu_{k-1}<\nu$, $h$ lies in $(h_--\nu,h_-+\nu)\cup(h_+-\nu,h_++\nu)$, so $\phi$ is bijective over $T\times\{z\}$ by hypothesis, and Claim 1(i) applies.

Now let, in case (b), $a_G(u)<\rho_j+\tau$, $b_G(u)>\sigma_j-2\tau$, and $|h-h_--\mu_j|<\nu'$; the other end of $A_s$ is treated in the same way. 
Let $s'<s$. If $j_{s'}>j$, then $\mu_{j_{s'}}\ge\mu_j+2\nu'>h-h_-$, so $h\notin
A_{s'}$. If $j_{s'}=j$, then $G_{s'}\ne G$, and $u\notin\operatorname{Touch}(G_{s'})$ by Lemma~\ref{lem:regions}(2). 
Hence $z\notin\operatorname{Act}_{s'}$ for all $s'<s$. Since $0<h-h_-<\mu_j+\nu'<\nu$, $\phi$ is bijective over $T\times\{z\}$, and Claim 1(i) applies.

\emph{Claim 3.} The map $\phi_{\bar s}$ is a homeomorphism over $E_F\times J_0$ in case (a), and over $E_F\times(h_--\nu,h_++\nu)$ in case (b).

Again it suffices to prove bijectivity over $T\times\{z\}$ for each $z=(u,h)$ in $\partial F\times J_0$, resp.\ in $\partial F\times(h_--\nu,h_++\nu)$. By Lemma~\ref{lem:regions}(3), $u\in \operatorname{Touch}(G')$ for some proper face $G'$; let $G_{s_0}$ be such a face of minimal dimension. 
By Lemma~\ref{lem:regions}(5), $u\in\operatorname{Good}(G_{s_0})\subseteq R_{s_0}$. If $s'>s_0$, then $u\notin\operatorname{Touch}(G_{s'})$: by minimality if $j_{s'}<j_{s_0}$, and by Lemma~\ref{lem:regions}(2) if $j_{s'}=j_{s_0}$. If $h\in A_{s_0}$, which is always the case in case (a) because $J_0\subseteq D_{s_0}\subseteq A_{s_0}$, then $s_0$ is the largest index $s'$ with $z\in\operatorname{Act}_{s'}$, and $z\in\operatorname{Rep}_{s_0}$ since $h\in D_{s_0}$. So Claim 1(ii), with $s=\bar s+1$, applies.
Otherwise we are in case (b), and $h\notin A_{s'}$ for all $s'\le s_0$,
since $A_{s'}\subseteq A_{s_0}$. So $z$ lies in no $\operatorname{Act}_{s'}$. Since $h\in(h_--\nu,h_++\nu)\setminus [h_-+\mu_{j_{s_0}},h_+-\mu_{j_{s_0}}]$ and $\mu_{j_{s_0}}<\nu$, its distance from at least one of $h_-,h_+$ is less than $\nu$. Claim 1(i) applies.

\emph{Construction of $\Phi_s$.} Suppose that $\Phi_1,\dots,\Phi_{s-1}$ have been constructed, and let $\Phi^{<s}$ be their concatenation, a homotopy from $\phi$ to $\phi_{s-1}$. Write $G=G_s$, $j=j_s$ and $c=c_s$, and let $Y=(C_s)_{\epsilon_s}\cap X_s$ be the $\epsilon_s$-neighborhood of $C_s$ in $X_s$.

\emph{Step 1.} Set $W_s=\phi_{s-1}^{-1}(V_s)$ and let $f_s\colon W_s\to V_s=X_s\times T_G$ be the restriction of $\phi_{s-1}$. The set $c^{-1}(\partial X_s)\cap(E_F\times J^+)$ lies in the open set $T\times\Omega_s$, over which $\phi_{s-1}$ is a homeomorphism by Claim 2.
Hence $W_s$ is a $2k$-manifold with boundary $f_s^{-1}(\partial X_s\times T_G)$. The restriction $f_s$ is proper and is a homeomorphism over the relative open neighborhood $V_s\cap(T\times\Omega_s)$ of $\partial X_s\times T_G$ in $V_s$.

\emph{Step 2: $f_s$ is a $2\delta_s/5$-equivalence over $Y$ with respect to $c$.} (i) Let $(g,\Theta,\Xi)$ be data for $\phi$ over $B_F\times J$ with respect to $Q$. Points of $c^{-1}(Y_{\kappa_s})$ satisfy $a_G<\rho_j+\kappa_s$ and $b_G>\sigma_j-\tau-\epsilon_s-\kappa_s$, and their $h$-coordinates lie within $\epsilon_s+\kappa_s<2\nu'$ of $D_s$, hence in $J$. 
So the data restrict to data for $\phi$ over $Y_{\kappa_s}$ with respect to $c$. Each of their tracks has $Q$-diameter less than $\delta$, so the $u$-coordinate varies by at most $\omega_\pi(\delta)<\tau/4$ along it, and the track lies in $T\times K_s\times\br$. By Lemma~\ref{lem:compare}(3) and the choice of $\delta$, its $c$-diameter is less than $\kappa_s+\delta\le 2\kappa_s$. 
Thus $\phi$ is a $2\kappa_s$-equivalence over $Y_{\kappa_s}$ with respect to $c$.

(ii) Every track of $\Phi^{<s}$ which meets $c^{-1}(Y_{3\kappa_s})$ has $c$-diameter less than $\kappa_s$. Indeed, by (I1) each nonconstant $\Phi_{s'}$-track lies in $V_{s'}$ and has $c_{s'}$-diameter, hence $u$-diameter, less than $\epsilon_{s'}$. 
So the $u$-coordinate varies by less than $\kappa_s$ along a track of $\Phi^{<s}$, and if the track meets $c^{-1}(Y_{3\kappa_s})$, on which $b_G>\sigma_j-\tau-\epsilon_s-3\kappa_s$, then $b_G>\sigma_j-2\tau$ along the whole track. A nonconstant $\Phi_{s'}$-subtrack of it, with $s'<s$, consists of points over $\operatorname{Touch}(G_{s'})$ at which $b_G>\sigma_j-2\tau$, and $\dim G_{s'}\ge j$. 
By Lemma~\ref{lem:regions}(2), $G\subseteq G_{s'}$, and by Lemma~\ref{lem:compare}(2) the $c$-diameter of the subtrack is at most its $c_{s'}$-diameter, which is less than $\epsilon_{s'}$. 
Summing over $s'<s$ gives the assertion, since $\sum_{s'<s}\epsilon_{s'}<\kappa_s$.

(iii) By (i), (ii) and Lemma~\ref{lem:perturb}, applied with $\delta=2\kappa_s$ and $\eta=\kappa_s$, $\phi_{s-1}$ is an $8\kappa_s$-equivalence over $Y$ with respect to $c$. The tracks of its data lie over $Y_{8\kappa_s}$.

(iv) Set $w_1=16\kappa_s$ and $O'=(T/T_G)\times\Omega_s$. 
In case (a) let $O=(T/T_G)\times\{\rho_j-\tau/2<a_G<\rho_j+w_1,\ b_G>\sigma_j-3\tau/2\}\times A_s$, and in case (b) let $O$ be the union of $(T/T_G)\times\{\rho_j-\tau/2<a_G<\rho_j+w_1,\ b_G>\sigma_j-3\tau/2\}\times (A_s)_{w_1}$ and $(T/T_G)\times\{a_G<\rho_j+w_1,\ b_G>\sigma_j-3\tau/2\}\times(\partial A_s)_{w_1}$. Let $r=\id\times r_G\times r_J$, where $r_G$ is the map of Lemma~\ref{lem:push} for $\rho=\rho_j$ and $w=w_1$, and $r_J$ is the identity in case (a) and the nearest-point retraction $\br\to A_s$ in case (b). 
Since $Lw_1<\tau/2$ and $2w_1<\nu'$, Lemma~\ref{lem:push} shows that $r$ maps $O$ into $X_s\cap O'$, moving points by at most $(L+1)w_1$, and $r$ is the identity on $O\cap X_s$. 
A point of $Y_{8\kappa_s}$ satisfies $a_G<\rho_j+8\kappa_s$ and $b_G>\sigma_j-3\tau/2$, and its $h$-coordinate lies within $8\kappa_s$ of $A_s$; in case (a) it lies in $A_s$, being within $\epsilon_s+8\kappa_s< 2\nu'$ of $D_s$. If such a point is not in the interior $X_s^\circ$ of $X_s$, then $a_G\ge\rho_j$ or, in case (b), its $h$-coordinate lies within $8\kappa_s$ of $\partial A_s$; in both cases it lies in $O$. 
Thus $Y_{8\kappa_s}\subseteq X_s^\circ\cup O\subseteq X_s^+$. By (iii) and Claim 2, Lemma~\ref{lem:restrict} applies to the restriction of $\phi_{s-1}$ over $X_s^+\times T_G$, and shows that $f_s$ is an $(8\kappa_s+2(L+1)w_1)$-equivalence over $Y$. 
Finally $8\kappa_s+32(L+1)\kappa_s\le40(L+2)\kappa_s=2\delta_s/5$.

\emph{Step 3.} By Steps 1 and 2 and Theorem~\ref{thm:FH}, there is a homotopy $H_s\colon W_s\times I\to V_s$ from $f_s$ to a map $f'_s$ which is a homeomorphism over $C_s\times T_G=T\times\operatorname{Rep}_s$, with $c$-tracks of diameter less than $\epsilon_s$, and constant on $f_s^{-1}(\partial X_s\times T_G)$.

\emph{Step 4.} Set $W_s^+=\phi_{s-1}^{-1}(X_s^+\times T_G)$, and extend $H_s$ to $W_s^+\times I$ by $H_s(x,r)=\phi_{s-1}(x)$ for $x\notin W_s$. 
This is continuous: $W_s$ is closed in $W_s^+$, and the closure of $W_s^+\setminus W_s$ meets $W_s$ only in $f_s^{-1}(\partial X_s\times T_G)$, where $H_s$ is constant, because $\partial X_s$ is the frontier of $X_s$ in $X_s^+$. 
Choose continuous functions $\psi_s,\chi_s\colon\br\to[0,1]$ as follows: $\psi_s=0$ on $(-\infty,\sigma_j-3\tau/2]$ and $\psi_s=1$ on $[\sigma_j-5\tau/4,\infty)$.
In case (a), $\chi_s$ has support in $A_s$ and equals $1$ on $(D_s)_{\epsilon_s}$, and in case (b), $\chi_s=1$. Apply Lemma~\ref{lem:cutoff} to $\phi_{s-1}$, with $V=E_F\times J^+$, $\varpi=\pi_0$, $V_2=X_s^+\times T_G$, the extended homotopy $H_s$, $\beta(u,h)=\psi_s(b_G(u))\chi_s(h)$ and $C_0=\operatorname{Rep}_s$. 
Its hypotheses hold: $\pi_0$-tracks are not longer than $c$-tracks, $\pi_0^{-1}(\operatorname{supp}\beta)\subseteq T\times\{b_G\ge \sigma_j-3\tau/2\}\times(\operatorname{supp}\chi_s\cap J^+)\subseteq V_2$, and $\beta=1$ on $(\operatorname{Rep}_s)_{\epsilon_s}$, because $b_G$ is $1$-Lipschitz and $\epsilon_s<\tau/4$. Let $\Phi_s$ be the resulting homotopy and $\phi_s$ its end. Points moved by $\Phi_s$ are moved by $H_s$, so they lie in $W_s$, and their tracks lie in tracks of $H_s$; this gives (I1). 
By Lemma~\ref{lem:cutoff}(1), $\phi_s^{-1}(T\times\operatorname{Rep}_s)=f_s'^{-1}(T\times \operatorname{Rep}_s)$ and $\phi_s=f'_s$ there, which gives (I2). 
Since the tracks of $H_s$ lie in $V_s$, Lemma~\ref{lem:cutoff}(2) gives (I3).

\noindent\emph{Control.} Each nonconstant track of $\Phi_s$ lies in $V_s$, so $a_{G_s}\le\rho_{j_s}\le\sigma_0$ at its points, and its $c_s$-diameter is less than $\epsilon_s\le\sigma_0$. By Lemma~\ref{lem:compare}(1), its $Q$-diameter is at most $\omega(2\sigma_0)+\sigma_0$. 
Hence the concatenation of $\Phi_1,\dots,\Phi_{\bar s}$, a homotopy from $\phi$ to
$\phi_{\bar s}$, has $Q$-tracks of diameter less than $\epsilon$. 
It is constant outside $\phi^{-1}(E_F\times[h_-+\nu',h_+-\nu'])$. Each point of a nonconstant track of it lies on a nonconstant track of some $\Phi_s$, hence in $V_s\subseteq E_F\times A_s\subseteq E_F\times[h_-+\nu',h_+-\nu']$. Finally $\phi_{\bar s}$ has the required property by Claim 3, since $J_0=[h_-+\nu,h_+-\nu]$. 
That completes the proof.
\end{proof}

We can now prove the main result of this section. For a map $q\colon N'\to B$ and $0\le t_1<1$ set $\cyl_{(t_1,1]}(q)=(N'\times(t_1,1))\cup B$, an open subset of $\cyl(q)$.

\begin{proposition}[Straightening]\label{prop:straighten}
Let $3\le k\le n$, let $\mathcal F$ be a set of $k$-faces of $P$, let $E'=\coprod_{F\in\mathcal F}E_F\subseteq E_k$, and let $q'=q_k|_{E'}\colon E'\to B=M_{\le k-1}$. Let $0\le a<1$, and let $p\colon N\to B$ be a map from a compact metrizable space $N$ such that $N\times(a,1)$ is a $2k$-manifold without boundary. 
Let $f\colon\cyl_{[a,1]}(p)\to\cyl_{[a,1]}(q')$ be level preserving and the identity on $B$. Suppose that $f$ has a level preserving inverse $g$, and that there are level preserving homotopies $gf\simeq\id$ and $fg\simeq\id$, all fixing $B$. For $F\in\mathcal F$ let $N_F$ be the set of points $x\in N$ with $f(x,a)\in E_F\times\{a\}$. 
Then there are $a<a'<t_1<1$ and a homotopy of $f$, through maps which are the identity on $B$ and map $N_F\times[a,1)$ into $E_F\times[a,1)$ for every $F\in\mathcal F$, constant on $(N\times[a,a'])\cup B$, to a map $f^\sharp$ which restricts to a homeomorphism $(f^\sharp)^{-1}(\cyl_{(t_1,1]}(q'))\to\cyl_{(t_1,1]}(q')$.
\end{proposition}

\begin{proof}
If $\mathcal F=\varnothing$, level preservation gives $N=\varnothing$, both cylinders are $B$, and the constant homotopy works for any $a<a'<t_1<1$. Assume henceforth that $\mathcal F\ne\varnothing$.
Since the sets $E_F\times[a,1)$ are open and closed in $E'\times[a,1)$ and all given maps and homotopies are level preserving, $f$ maps $N_F\times[a,1)$ into $E_F\times[a,1)$, $g$ maps $E_F\times[a,1)$ into $N_F\times[a,1)$, and the given homotopies preserve these sets. 
The same holds for all homotopies constructed below, because their tracks are paths in $E'\times[a,1)$. So everything splits as a disjoint union over $F\in\mathcal F$, and we may apply Lemma~\ref{lem:slab} to each $F$.

We use the height coordinate $h=(t-a)/(1-t)\in[0,\infty)$ on both cylinders, and the control map $Q=q'\times\id\colon E'\times[0,\infty)\to B\times[0,\infty)$, with the sum metric. 
By Corollary~\ref{cor:controlled-slices}, and since all given maps and homotopies are level preserving, for every $\delta>0$ there is a height $\bar h(\delta)\ge0$ such that for every compact interval $J\subseteq [\bar h(\delta),\infty)$ and every open interval $J^+\supseteq J$ in $(0,\infty)$, the restriction $N\times J^+\to E'\times J^+$ of $f$ is a $\delta$-equivalence over $B\times J$ with respect to $Q$, with the restrictions of $g$ and of the given homotopies as data. 
A height which works for $\delta$ also works for every larger $\delta$, and every larger height works as well. 
Hence, choosing such heights for the numbers $2^{-m}$, taking running maxima over $m$, and using for arbitrary $\delta$ the value at the largest $2^{-m}\le\delta$, we may assume that $\bar h$ is nonincreasing.

Let $\delta_a(\epsilon)$ be the minimum over $F\in\mathcal F$ of the numbers $\delta$ given by Lemma~\ref{lem:slab} for $J=[0,3]$, $\nu=1$ and $J^+=(-1.1,4.1)$, and let $\delta_b(\epsilon)$ be the corresponding minimum for $J=[0,4]$, $\nu=1/2$ and $J^+=(-0.6,4.6)$. 
Since $Q$ is invariant under translation of the height coordinate, the lemma holds with these numbers for all translates of these intervals. A number $\delta$ which works for $\epsilon$ works for all larger $\epsilon$, and every smaller positive number works as well. 
Hence, choosing such numbers for $\epsilon=2^{-m}$, taking running minima over $m$, and using for arbitrary $\epsilon$ the value at the largest $2^{-m}\le\epsilon$, we may assume that $\delta_a$ and $\delta_b$ are nondecreasing functions with $\delta_a(\epsilon),\delta_b(\epsilon)\le \epsilon$. Set
\[
 \epsilon^\flat=\min\{\epsilon,\delta_b(\epsilon)\}/10,\qquad
 D(\epsilon)=\min\{\delta_a(\epsilon^\flat),\delta_b(\epsilon)\}/10.
\]
These are positive nondecreasing functions of $\epsilon$. Let $\bar h_0=\bar h(D(1))$, and for $i\ge1$ let $\epsilon_i$ be the smallest number $2^{-m}$ with $0\le m\le i$ and $\bar h(D(2^{-m}))\le\bar h_0+4i$. 
Then $\epsilon_1\ge\epsilon_2\ge\cdots$, $\epsilon_i\to0$, and $\bar h(D(\epsilon_i))\le\bar h_0+4i$ for all $i$. Also $\epsilon_1^\flat\ge\epsilon_2^\flat\ge\cdots$.

\emph{Even slabs.} For $i\ge1$ let $J_i^{ev}=[\bar h_0+4i,\bar h_0+4i+3]$ and $J_i^{ev,+}=(\bar h_0+4i-1.1,\bar h_0+4i+4.1)$. The restriction of $f$ to $N\times J_i^{ev,+}$ is a $D(\epsilon_i)$-equivalence over $B\times J_i^{ev}$, and $D(\epsilon_i)\le\delta_a(\epsilon_i^\flat)$. 
By Lemma~\ref{lem:slab}(a), it is homotopic, by a homotopy with $Q$-tracks of diameter less than $\epsilon_i^\flat$, to a map which is a homeomorphism over $E'\times[\bar h_0+4i+1,\bar h_0+4i+2]$; the homotopy is constant outside $N\times[\bar h_0+4i+\nu_a,\bar h_0+4i+3-\nu_a]$, where $\nu_a=1/(2k+2)$, and its nonconstant tracks lie in $E'\times[\bar h_0+4i+\nu_a,\bar h_0+4i+3-\nu_a]$. 
Extended by the constant homotopy, these homotopies have disjoint supports, and they combine to a homotopy $\Phi^{ev}$ from $f$ to a map $f^{ev}$. 
The even homotopy changes height by at most $1/10$.
Thus $f^{ev}$ is proper on the half-cylinder, since the inverse image of a compact set is closed and lies in $N$ times a bounded closed height interval. 
The fibers of $f^{ev}$ over $E'\times[\bar h_0+4i+1,\bar h_0+4i+2]$ are those of the end of the $i$th homotopy, so $f^{ev}$ is bijective, hence a homeomorphism, over this set.

\emph{Odd slabs.} For $i\ge1$ let $m_i=\bar h_0+4i+3/2$, $J_i^{odd}=[m_i,m_{i+1}]$, $J_i^{odd,+}=(m_i-0.6,m_{i+1}+0.6)$, and $W_i=(f^{ev})^{-1}(E'\times J_i^{odd,+})$, an open subset of $N\times(0,\infty)$. 
Apply Lemma~\ref{lem:perturb} with $c=Q$, $Y=B\times J_i^{odd}$, $\delta=D(\epsilon_i)$, $\eta=\epsilon_i^\flat$ and $\Phi=\Phi^{ev}$. 
Its hypotheses hold: $f$ is a $D(\epsilon_i)$-equivalence over $Y_\eta\subseteq B\times[\bar h_0+4i,\infty)$, and a nonconstant track of $\Phi^{ev}$ which meets $Y_{\delta+\eta}$ belongs to the $i$th or the $(i+1)$st homotopy, so it has $Q$-diameter less than $\epsilon_i^\flat$. 
Hence $f^{ev}$ is a $(2D(\epsilon_i)+4\epsilon_i^\flat)$-equivalence over $Y$, and $2D(\epsilon_i)+4\epsilon_i^\flat\le6\delta_b(\epsilon_i)/10\le0.6$. 
The tracks of its data have $Q$-diameter less than $0.6$ and meet $E'\times J_i^{odd}$, so they lie over $J_i^{odd,+}$, and the data restrict to data for the proper map $\phi_i=f^{ev}|\colon W_i\to E'\times J_i^{odd,+}$, which is therefore a $\delta_b(\epsilon_i)$-equivalence over $B\times J_i^{odd}$. 
Since $(m_i-1/2,m_i+1/2)=(\bar h_0+4i+1,\bar h_0+4i+2)$, the map $\phi_i$ is a homeomorphism over $E'\times\bigl((m_i-1/2,m_i+1/2)\cup(m_{i+1}-1/2,m_{i+1}+1/2)\bigr)$. By Lemma~\ref{lem:slab}(b), $\phi_i$ is homotopic, by a homotopy with $Q$-tracks of diameter less than $\epsilon_i$, to a map which is a homeomorphism over $E'\times(m_i-1/2,m_{i+1}+1/2)$. 
The homotopy is constant outside the compact set $\phi_i^{-1}(E'\times[m_i+\nu_b,m_{i+1}-\nu_b])$, where $\nu_b=1/(4k+4)$, and its nonconstant tracks lie in $E'\times[m_i+\nu_b,m_{i+1}-\nu_b]$. Extended by the constant homotopy, these homotopies have disjoint supports, and they combine to a homotopy $\Phi^{odd}$ from $f^{ev}$ to a map $f^\sharp$. 
For every $i\ge1$, the fibers of $f^\sharp$ over $E'\times[m_i,m_{i+1}]$ are those of the end of the $i$th homotopy, and the same holds over $E'\times(m_1-1/2,m_1]$ for $i=1$. 
Hence $f^\sharp$ is bijective over $E'\times(m_1-1/2,\infty)$.

\emph{Continuity and conclusion.} Let $\Phi$ be the concatenation of $\Phi^{ev}$ and $\Phi^{odd}$, extended by the constant homotopy on $B$. The homotopies of the slabs have disjoint supports, which form a locally finite family in $N\times[a,1)$, so $\Phi$ is continuous on $(N\times[a,1))\times I$. 
It is constant on the levels with $h\le \bar h_0+4$, because the $Q$-tracks of $\Phi^{ev}$ have $h$-diameter less than $1/10$. A point at height $h\ge \bar h_0+4$ is moved by at most one even and one odd homotopy, whose indices tend to infinity with $h$; so the $Q$-diameter of its track under $\Phi$ tends to $0$ as $h\to\infty$. Since $f$ is the identity on $B$, and a sequence $(y_m,t_m)$ in $E'\times[a,1)$ converges in $\cyl(q')$ to $b\in B$ if and only if $t_m\to1$ and $q'(y_m)\to b$, $\Phi$ is continuous at the points of $B\times I$. 
It is a homotopy through maps which are the identity on $B$ and map $N\times[a,1)$ into $E'\times[a,1)$.
Let $a'$ and $t_1$ be the points with heights $\bar h_0+4$ and $m_1-1/2$. The map $f^\sharp$ satisfies $(f^\sharp)^{-1}(B)=B$, and it is bijective over the open set $\cyl_{(t_1,1]}(q')$. Since $\cyl_{[a,1]}(p)$ is compact and $\cyl_{[a,1]}(q')$ is Hausdorff, $f^\sharp$ restricts to a homeomorphism $(f^\sharp)^{-1}(\cyl_{(t_1,1]}(q'))\to\cyl_{(t_1,1]}(q')$. 
That completes the proof.
\end{proof}

\subsection{Complementary cores and gluing}

After the straightening, the complements of the neighborhoods are compact manifolds with boundary. The following lemma describes the map on these complements.

\begin{lemma}[Complementary pairs]\label{lem:complement}
In the neighborhood setting suppose that $f$ restricts to a homeomorphism $U\to V'$ with $f(N)=N'$, and that the frontiers $N$ and $N'$ are closed manifolds, bicollared in $X\setminus A$ and $V\setminus B$. Set $W=X\setminus\ocyl(p)$ and $Z=V\setminus\ocyl(q)$, compact manifolds with boundaries $N$ and $N'$. 
Then $f$ is stratified homotopic rel $U$ to a map $f''$ with $f''(W)\subseteq Z$. The map $f''|_W\colon(W,\partial W)\to (Z,\partial Z)$ is a homotopy equivalence restricting to the homeomorphism $f|_N\colon N\to N'$. 
It induces a bijection of components and maps the boundary of each component of $W$ homeomorphically onto the boundary of the corresponding component of $Z$.
\end{lemma}

\begin{proof}
We have $V\setminus B=(N'\times[0,1))\cup Z$ with intersection $N'\times\{0\}$. The maps $r_s([y,t])=[y,(1-s)t]$ on $N'\times[0,1)$ and $r_s=\id$ on $Z$ form a homotopy of $V\setminus B$, fixing $Z$, from the identity to a retraction $r_1$ onto $Z$. 
Since $W\cap A=\varnothing$ and $f$ preserves strata, $f(W)\subseteq V\setminus B$. Set $f_s=r_s\circ f$ on $W$ and $f_s=f$ on $U$. 
These agree on $W\cap U=N$, because $f(N)=N'$ is fixed by $r_s$. This is a stratified homotopy rel $U$, and $f''=f_1$ maps $W$ into $Z$.

The inclusions $W\subseteq X\setminus A$ and $Z\subseteq V\setminus B$ are homotopy equivalences, by pushing the cylinder coordinate to $0$. The map $f''$ is stratified homotopic to $f$, so it restricts to a homotopy equivalence $X\setminus A\to V\setminus B$. 
The commutative square formed with the inclusions shows that $f''|_W\colon W\to Z$ is a homotopy equivalence. Identify $\partial W$ with $\partial Z$ by $f|_N$. 
Both boundary inclusions have the homotopy extension property by their collars. Proposition~0.19 of \cite{Hatcher} now gives a homotopy inverse and inverse homotopies relative to this common boundary. 
It induces a bijection $\sigma$ of components and maps each component $W_\alpha$ into $Z_{\sigma(\alpha)}$, hence $\partial W_\alpha$ into $\partial Z_{\sigma(\alpha)}$; each restriction $W_\alpha\to Z_{\sigma(\alpha)}$ is a homotopy equivalence. 
Since $f''|_N$ is a bijection $N\to N'$ and $\sigma$ is a bijection, $f''(\partial W_\alpha)=\partial Z_{\sigma(\alpha)}$.
\end{proof}

We recall the following definition.

\begin{definition}\label{def:rigid-rel}
A compact $d$-manifold $Z$ with boundary is \emph{topologically rigid rel $\partial Z$} if every homotopy equivalence $f:W\to Z$ from a compact $d$-manifold which restricts to a homeomorphism of boundaries is homotopic, rel $\partial W$, to a homeomorphism.
\end{definition}

\begin{example}\label{ex:relative-rigidity}
If $r+s\geq5$, the manifold $T^r\times D^s$ is topologically rigid rel boundary. This is a known case of the Borel conjecture for manifolds with boundary: $T^r\times D^s$ is aspherical, with fundamental group $\bz^r$, and the uniqueness part of that conjecture holds for compact aspherical manifolds of dimension at least five with fundamental group $\bz^r$; see \cite[Theorems A and D]{DavisHillman2025}. Asphericity of the boundary is not required there.
\end{example}

\begin{proposition}[Rigidity after neighborhoods have been matched]\label{prop:gluing}
Suppose compact Hausdorff stratified spaces admit finite closed covers
\[
 X=N_X\cup\coprod_i W_i,\qquad V=N_V\cup\coprod_i Z_i,
\]
where $N_X$ and $N_V$ are closed, the $W_i$ are pairwise disjoint, the $Z_i$ are pairwise disjoint, and $W_i,Z_i$ are compact manifolds of matching dimensions, each lying in a single ambient stratum, and $W_i\cap N_X=\partial W_i$, $Z_i\cap N_V=\partial Z_i$.
Let $A\subseteq X$ be closed, and let $f\colon X\to V$ be a stratified map such that $f|_{N_X}\colon N_X\to N_V$ is a homeomorphism and each $f|_{W_i}\colon W_i\to Z_i$ is a homotopy equivalence restricting to a homeomorphism $\partial W_i\to\partial Z_i$. Suppose that every $Z_i$ is topologically rigid rel boundary, and that $f|_{W_i}$ is a homeomorphism onto $Z_i$ whenever $W_i\setminus\partial W_i$ meets $A$. 
Then $f$ is stratified homotopic rel $A$ to a homeomorphism.
\end{proposition}
\begin{proof}
For each $i$ such that $f|_{W_i}$ is not a homeomorphism, relative rigidity deforms $f|_{W_i}$ to a homeomorphism onto $Z_i$ while fixing $\partial W_i$. We use the constant homotopy on $N_X$ and on the remaining pieces, which contain all points of $A$ outside $N_X$. 
These finitely many homotopies agree on intersections. The sets $N_X\times I$ and $W_i\times I$ form a finite closed cover of $X\times I$, so the pasted homotopy is continuous. 
They preserve ambient strata, since each moving piece and its target lie in a single corresponding stratum. The resulting map is a bijection obtained by gluing homeomorphisms, and hence a homeomorphism of compact Hausdorff spaces.
\end{proof}

\section{Rigidity}\label{sec:proof}

In this section we prove the Main Theorem.

\begin{proof}[Proof of Theorem \ref{main_thm}]
We use the face strata $X_F$ of $X$ (Convention~\ref{conv:skeleta}). By Corollary~\ref{cor:X-strata}, $X_F$ is a connected $2k$-manifold when $\dim F=k$, $Y\supseteq X_{\le2}$, and $f$ maps $Y$ homeomorphically onto the union of the corresponding strata of $M$. If $n\le2$, then $Y=X$ and there is nothing to prove.

The proof is by induction on $k$. Let $3\le k\le n$, and assume inductively that $f$ is a homeomorphism from $X_{\le k-1}\cup Y$ onto the union of the corresponding strata of $M$. We construct a stratified homotopy of $f$, rel $X_{\le k-1}\cup Y$, to a map with the same property for $k$. For $k=n$ this gives a homeomorphism $X\to M$ stratified homotopic to $f$ rel $Y$, which proves the theorem.

Set $A=X_{\le k-1}$ and $B=M_{\le k-1}$, and identify $A$ with $B$ by $f$. Call a stratum $X_F$ with $\dim F=k$ \emph{fixed} if it lies in $Y$. Since $Y$ is closed and $f(X_F)=S_F$, $f$ then maps $\cl(X_F)$ homeomorphically onto $\pi^{-1}(F)$. 
If every $k$-face stratum is fixed, then $X_{\le k}\cup Y=A\cup Y$ and the constant homotopy completes this stage. We may therefore assume that there is a non-fixed $k$-face stratum. 
All constructions below take place in $X_{\le k}$ and $M_{\le k}$, which, with their face strata, are compact manifold stratified spaces by Lemma~\ref{lem:grouping}(4), applied to $f$ and to $\id_M$; the restriction of $f$ is a stratified homotopy equivalence $X_{\le k}\to M_{\le k}$. The constructions are made separately on the fixed and the non-fixed strata.

\emph{Step 1: cylinders.} Let $V'=\cyl(q_k)$ be the neighborhood of $B$ in $M_{\le k}$ given by Proposition~\ref{prop:targetcyl}. For each fixed stratum $X_F$, the preimage under the homeomorphism $f|\colon\cl(X_F)\to\pi^{-1}(F)$ of $V'\cap\pi^{-1}(F)$, which is the mapping cylinder of $q_k|_{E_F}\colon E_F\to\pi^{-1}(\partial F)$, is a mapping cylinder neighborhood of $\cl(X_F)\cap A$ in $\cl(X_F)$. Let $X'$ be the union of $A$ and the non-fixed strata $X_F$, $\dim F=k$; it is closed, since the strata $X_F$ with $\dim F=k$ are open in $X_{\le k}$. 
Proposition~\ref{prop:source-neighborhood} gives a mapping cylinder neighborhood of $A$ in $X'$ whose frontier is a compact metrizable space $N^\flat$ such that $N^\flat\times(0,1)$ is a $2k$-manifold. The mapping cylinder of a disjoint union of maps to $A$ is the union of the individual cylinders along $A$, so these neighborhoods together form a mapping cylinder neighborhood $U=\cyl(p)$, $p\colon N\to A$, of $A$ in $X_{\le k}$, where $N$ is compact metrizable and $N\times(0,1)$ is a $2k$-manifold. 
On the fixed part of $U$, $f$ is a level preserving homeomorphism onto the corresponding part of $V'$.

\emph{Step 2: germs.} We are in the neighborhood setting of Convention~\ref{conv:nbhd}. Apply the homotopy of the proof of Lemma~\ref{lem:push-in} to the non-fixed part of $U$ only (it is constant outside that part), and replace the non-fixed part of $U$ by its part of heights $[1/4,1]$. Now $f(U)\subseteq V'$. By Corollary~\ref{cor:a}, with $C$ the union of the fixed strata of $U$, $f|_U\colon U\to V'$ is a stratified homotopy equivalence rel $A$, with inverse equal to $f^{-1}$ and constant homotopies on the closure of the fixed part.

\emph{Step 3: level preservation.} Lemma~\ref{lem: stratified to level pres} gives a stratified homotopy rel $N\times\{0\}\cup A$, extended by the constant homotopy outside $U$, to a map that is level preserving on heights $[1/2,1]$, with level preserving inverse data fixing $B$. 
On the fixed part the homotopy is constant, because $f$ is already level preserving there: in the formulas of that proof $r(x,t)=t$, the normalization does not change the inverse $f^{-1}$, and the interpolating homotopies are constant.

\emph{Step 4: straightening.} The inverse data of Step 3 are stratified, so they preserve the non-fixed part, which lies over the union $E'$ of the components $E_F$ of $E_k$ with $X_F$ non-fixed. Hence Proposition~\ref{prop:straighten} applies to the non-fixed part, at heights $[1/2,1]$, with $q'=q_k|_{E'}$. It gives a homotopy of the non-fixed part which is constant on $A$ and near $N\times\{1/2\}$ and which maps the part of $U$ in each non-fixed stratum $X_F$ into $S_F$; extended by the constant homotopy, it is a stratified homotopy of $f$, rel $A$. 
Let $t_1<1$ be as in the proposition, and denote the new map again by $f$. Let $K$ be the set of points of the closures of the non-fixed strata $X_F$, $\dim F=k$, which do not lie in $A$ or in the non-fixed part of $N\times(1/2,1)$. 
It is compact and disjoint from $A$, so $f(K)$ is a compact set disjoint from $B$, since $f^{-1}(B)=A$. 
The sets $\cyl_{[t,1]}(q_k)$, $t<1$, form a neighborhood basis of $B$ (see the proof of Lemma~\ref{lem:push-in}), so after increasing $t_1$ we may assume that $f(K)$ does not meet $\cyl_{(t_1,1]}(q_k)$. Then every point of the non-fixed strata which $f$ maps into $\cyl_{(t_1,1]}(q_k)$ lies in the part of $\cyl_{[1/2,1]}(p)$ to which the proposition applies. 
On the fixed part, $f$ is a level preserving homeomorphism, and $f$ maps the closures of the fixed strata homeomorphically onto the corresponding sets $\pi^{-1}(F)$. Hence $f$ is bijective over $\cyl_{(t_1,1]}(q_k)$, and it restricts to a homeomorphism from $f^{-1}(\cyl_{(t_1,1]}(q_k))$ onto $\cyl_{(t_1,1]}(q_k)$, since $X_{\le k}$ is compact.

\emph{Step 5: complements and rigidity.} Fix $t_2\in(t_1,1)$, and set $U''=f^{-1}(\cyl_{[t_2,1]}(q_k))$ and $N''=f^{-1}(E_k\times\{t_2\})$. The map $f$ restricts to a homeomorphism from $U''$ onto $\cyl_{[t_2,1]}(q_k)$ which is the identity on $A=B$. Since $\cyl_{[t_2,1]}(q_k)$ is a mapping cylinder neighborhood of $B$, homeomorphic to $\cyl(q_k)$ by an affine change of height, $U''$ is a mapping cylinder neighborhood of $A$ with frontier $N''$, and $f(N'')=E_k\times\{t_2\}$. 
In particular $N''$ is a closed $(2k-1)$-manifold, although the frontier $N$ of Step 1 need not be one. Both frontiers are bicollared in $X_{\le k}\setminus A$ and $M_{\le k}\setminus B$, because $f$ is a homeomorphism over $E_k\times(t_1,1)$. Apply Lemma~\ref{lem:complement} to $U''$ and $\cyl_{[t_2,1]}(q_k)$. 
The complementary components of $M_{\le k}$ are cores $T^k\times D^k$, as in the proof of Proposition~\ref{prop:targetcyl}. On fixed strata the homotopy of Lemma~\ref{lem:complement} is constant, since their complementary pieces already map into the cores, where $r_s$ is the identity, and the homotopy fixes $U''$. 
Each core is topologically rigid rel boundary by Example~\ref{ex:relative-rigidity}, since $2k\geq6$. 
Apply Proposition~\ref{prop:gluing} with $N_X=U''$, $N_V=\cyl_{[t_2,1]}(q_k)$, the components of $W$ and $Z$ as the pieces, and the closed set $A\cup(Y\cap X_{\le k})$. The target cylinder is compact and closed, and $U''$ is its closed preimage. The components of $W$ which meet $Y$ lie in fixed strata, where $f$ is a homeomorphism onto the corresponding cores. The proposition gives a stratified homotopy of $f|_{X_{\le k}}$, constant on $A\cup(Y\cap X_{\le k})$, to a homeomorphism $X_{\le k}\to M_{\le k}$.

\emph{Step 6: extension.} The homotopies of Steps 2--5 are homotopies of $f|_{X_{\le k}}$ which are stratum preserving along $I$ and constant on $A\cup(Y\cap X_{\le k})$. Together with the constant homotopy on $Y$, they form a homotopy of $f|_{X_{\le k}\cup Y}$ which is constant on $Y$. If $k\le n-1$, Corollary~\ref{cor:extension} extends it to a homotopy of $f$ which is stratum preserving along $I$ and constant on $Y$; it is also constant on $A$. 
The new map is a stratified homotopy equivalence, and it is a homeomorphism from $X_{\le k}\cup Y$ onto the union of the corresponding strata of $M$. For $k=n$ we have $X_{\le n}=X$, and no extension is needed. That completes the inductive step, and the proof of the Main Theorem.
\end{proof}

\subsection*{AI disclosure} We used LLMs for proofreading and improving the writing. The authors take full responsibility for the results.

\end{document}